\documentclass[a4paper,11pt]{article}
\usepackage{inputenc}
\ifdefined\UseLegacyTextSymbols\UseLegacyTextSymbols\fi

\usepackage{authblk}
\usepackage[table]{xcolor}
\usepackage{color}
\usepackage{amsmath}
\usepackage{amssymb}
\usepackage{amsthm}
\usepackage{booktabs}
\usepackage{xcolor,graphicx,float}
\usepackage{hyperref}
\IfFileExists{soul.sty}{\usepackage{soul}}{}
\usepackage{indentfirst}
\hypersetup{
	pdftitle={A shifting technique for vector spaces},
	pdfauthor={Yao Li, Benjian Lv, and Jie Wen},
	colorlinks=true,
	linkcolor=blue,
	anchorcolor=blue,
	urlcolor=black,
	citecolor=blue}
\usepackage{enumitem}
\setlist[itemize]{itemsep=0pt, topsep=0pt}
\usepackage{tikz}
\usepackage{subcaption}
\usepackage{caption}

\definecolor{yalv}{RGB}{150,194,78}
\definecolor{tonglv}{RGB}{43,174,133}
\usepackage[
a4paper,
textwidth=16cm,
textheight=23cm,
centering
]{geometry}

\theoremstyle{plain}
\newtheorem{theorem}{\bf Theorem}[section]
\newtheorem{lemma}[theorem]{\bf Lemma}
\newtheorem{proposition}[theorem]{\bf Proposition}
\newtheorem{corollary}[theorem]{\bf Corollary}
\newtheorem{maincorollary}{\bf Corollary}[section]

\newtheorem{definition}{\bf Definition}[section]
\theoremstyle{remark}

\newtheorem{claim}{\bf Claim}

\numberwithin{equation}{section}

\newcommand{\one}{\mathbf{1}}
\let\qb\scn
\newcommand{\Span}[1]{\langle #1\rangle}
\newcommand{\Fc}{\mathcal F}
\newcommand{\Cc}{\mathcal C}
\newenvironment{claimproof}
  {\begin{proof}[Proof of the claim]}
  {\end{proof}}

\title{\bf A shifting technique for vector spaces}
\author[1]{Yao Li\thanks{E-mail: \text{yaoli@mail.bnu.edu.cn}}}
\author[1]{Benjian Lv\thanks{Corresponding author. E-mail: \text{bjlv@bnu.edu.cn}}}
\author[1]{Jie Wen\thanks{E-mail: \text{jwen@mail.bnu.edu.cn}}}
\affil[1]{\small Laboratory of Mathematics and Complex Systems (Ministry of Education), School of Mathematical Sciences, Beijing Normal University, Beijing 100875, China}
\date{}
\begin{document}
	\renewcommand{\baselinestretch}{1.2}
	\maketitle
	\begin{abstract}
		\medskip
We extend the celebrated shifting technique of Erd\H{o}s, Ko and Rado
to finite vector spaces. Using this technique, we give unified and purely
combinatorial proofs of the vector space versions of the classical
Erd\H{o}s--Ko--Rado and Katona theorems, including characterizations
of all extremal configurations. Moreover, we establish a complete
$r$-wise intersection theorem for vector spaces, determining maximum-sized
$r$-wise $t$-intersecting families of $k$-dimensional
subspaces for all choices of the parameters.
As an unexpected application of our technique, we obtain two exact
results in extremal graph theory. First, we prove a sharp weighted
extension of the classical Erd\H{o}s--Hanani theorem on $r$-cliques, 
and thereby determine the maximum number of copies of $K_r^-$ in
a graph with a given number of edges. Second, for every finite symplectic space,
we determine graphs of given order and size maximizing the number
of homomorphisms to its fully looped orthogonality graph.


Counting subgraphs;\;Graph homomorphisms
	\end{abstract}

\section{Introduction}

The Erd\H{o}s--Ko--Rado theorem is a cornerstone of
extremal set theory. In their seminal paper published in 1961,
Erd\H{o}s, Ko and Rado~\cite{EKR} introduced the shifting technique,
which has since become one of the most powerful tools in extremal
combinatorics (see, e.g., Frankl~\cite{Shifting}).

Many classical problems in extremal set theory have natural analogues
for vector spaces over finite fields. Can the shifting technique be
extended to families of subspaces? Attempts to do so date back
to the work of Deza and Frankl~\cite{DF} in 1983, and the question
has since attracted considerable attention (see, e.g.,~\cite{FTsurvey,GM}).

In this paper, we give an affirmative answer by introducing a shifting technique for families of subspaces. We apply it to settle several fundamental intersection problems for vector spaces. Probably surprisingly, the approach applies to extremal graph theory. Let us begin with the applications and introduce the technique in
Section~\ref{sec:shift}.

\subsection{Intersection theorems for vector spaces}\label{sec:intersection-intro}

We use $[n]=\{1,2,\ldots,n\}$ to denote the standard $n$-set, and
set $[a,b]=\{a,a+1,\ldots,b\}$ for $a\leq b$. Denote by
$\binom{[n]}k$ the family of all $k$-subsets of $[n]$. A family
$\Fc$ of subsets of $[n]$ is \emph{$t$-intersecting} if
$|F\cap F'|\geq t$ for all $F,F'\in\Fc$. The Erd\H{o}s--Ko--Rado theorem~\cite{EKR} states that if $n$ is
sufficiently large depending on $k$ and $t$, then every $t$-intersecting
family $\Fc\subseteq\binom{[n]}k$ has size at most $\binom{n-t}{k-t}$,
and every family attaining the bound consists of all $k$-subsets
containing a fixed $t$-subset. Another classical result, due to
Katona~\cite{Katona}, determines the maximum size of a $t$-intersecting
family of subsets of $[n]$ without the uniformity assumption.

Determining the sharp threshold for the
Erd\H{o}s--Ko--Rado bound was a major open problem. The original
paper~\cite{EKR} showed that $n\geq2k$ suffices for $t=1$.
Frankl~\cite{Frankl78} made a breakthrough by determining the sharp
threshold $n\geq(t+1)(k-t+1)$ for $t\geq15$. Wilson~\cite{Wilson}
subsequently gave an ingenious algebraic proof valid for all $t\geq1$.
For smaller $n$, Frankl~\cite{Frankl78} made a general conjecture on the maximum size. In 1997, Ahlswede and Khachatrian~\cite{AK}
settled this conjecture by establishing the
celebrated \emph{complete intersection theorem}, which determines
all $t$-intersecting families of maximum size in $\binom{[n]}k$
for all values of $n$, $k$ and $t$.

The notion of intersection arises naturally for many combinatorial
objects, and the study of intersection problems has led to a wealth
of results and methods. For a systematic introduction to intersection
problems, we refer the reader to the surveys~\cite{Ellis,FTsurvey} and
the monographs~\cite{FTbook,GM}.

Finite vector spaces provide a particularly well-studied setting
in which many classical extremal problems for sets have natural
analogues. Let $V$ be an $n$-dimensional vector space over a finite
field of order $q$. We refer to a $k$-dimensional
subspace as a \emph{$k$-subspace}. For an $m$-subspace $W$ of $V$, write
$\qb Wk$ for the family of all $k$-subspaces in $W$. Its cardinality
is given by the Gaussian binomial coefficient
\[
\qb mk=\prod_{i=0}^{k-1}\frac{q^{m-i}-1}{q^{k-i}-1}.
\]
We suppress the dependence on $q$ and set $\qb m0=1$
and $\qb mk=0$ if $k<0$ or $k>m$. A family $\Fc$ of subspaces of $V$
is \emph{$t$-intersecting} if $\dim(F\cap F')\geq t$ for all
$F,F'\in\Fc$. Let us present the Erd\H{o}s--Ko--Rado theorem for
vector spaces.

\begin{theorem}[{\cite{FW,Hsieh,Tanaka}}]\label{thm:main}
	Let $n\geq2k\geq2t$ and $t\geq1$. If $\Fc\subseteq\qb Vk$ is
	$t$-intersecting, then
	\[
	|\Fc|\leq\qb{n-t}{k-t}.
	\]
	Moreover, equality holds only if $\Fc$ consists of all $k$-subspaces
	containing a fixed $t$-subspace, or $n=2k$ and $\Fc$ consists of
	all $k$-subspaces of a fixed $(2k-t)$-subspace.
\end{theorem}

It took more than three decades to establish
Theorem~\ref{thm:main} in full generality. 
In 1975, Hsieh~\cite{Hsieh} proved
Theorem~\ref{thm:main} for $n\geq2k+1$ and $(n,q)\ne(2k+1,2)$.
The remaining cases turned out to be considerably more difficult.
For $n=2k$ and $t=1$, Greene and Kleitman~\cite{GK} gave a short proof of the upper bound. In 1986, Frankl and
Wilson~\cite{FW} established the upper bound for all $n\geq2k$
by a linear algebra argument.

The characterization of equality, especially for $n=2k$, proved particularly challenging. For $t=1$, Newman~\cite{Newman} settled this problem
by analyzing the equality case in a Hoffman-type spectral bound.
We also mention the related work of Ihringer~\cite{Ihringer}
on the case $n=2k$.
For general $t$, Frankl and Wilson~\cite{FW} had already suggested
that there were likely to be exactly two types of extremal families. It was not until 2006 that Tanaka~\cite{Tanaka} confirmed this by an elegant argument drawing deeply on the theory of association schemes.

To the best of the authors' knowledge, all previous proofs of the
Erd\H{o}s--Ko--Rado theorem for vector spaces in full generality
rely on algebraic methods. Using our shifting technique, we give
a unified, self-contained and purely combinatorial proof of Theorem \ref{thm:main}.

We next turn to families of subspaces of arbitrary dimensions. Blokhuis et al.~\cite{BBCFMPS} proved the vector
space analogue of Katona's theorem for $t=1$. Frankl and Tokushige~\cite{FT}
established the upper bound for all $t\geq1$ and characterized
the extremal families for $t\geq2$. They derived the upper bound
from a vector space version of Katona's classical intersection
shadow theorem~\cite{Katona}, using the ranks of inclusion matrices.
Using shifting, we give a short combinatorial proof of
Theorem~\ref{thm:katona} for all $t\geq1$.

\begin{theorem}[{\cite{BBCFMPS,FT}}]\label{thm:katona}
	Let $1\leq t\leq n$ and let $\Fc$ be a $t$-intersecting family of
	subspaces of $V$.
	\begin{itemize}
		\item[\rm(i)] If $n+t=2d$, then
		$|\Fc|\leq\sum_{k=d}^n\qb nk$.
		Equality holds if and only if $\Fc$ consists of all subspaces of
		dimension at least $d$.
		\item[\rm(ii)] If $n+t=2d+1$, then
		$|\Fc|\leq\sum_{k=d+1}^n\qb nk+\qb{n-1}d$.
		Equality holds if and only if $\Fc$ consists of all subspaces of
		dimension at least $d+1$ and either all $d$-spaces in a fixed
		hyperplane or, when $t=1$, all $d$-spaces containing a fixed~line.
	\end{itemize}
\end{theorem}

We next consider a natural generalization of $t$-intersection.
For $r\geq2$, a family $\Fc$ of sets is \emph{$r$-wise $t$-intersecting} if
$|F_1\cap\cdots\cap F_r|\geq t$ for all $F_1,\ldots,F_r\in\Fc$.
The problem of determining the largest $r$-wise $t$-intersecting
families in $\binom{[n]}k$ has been extensively studied
(see, e.g.,~\cite{F76,F91}). For $t=1$,
Frankl~\cite{F76} proved that if $(r-1)n\geq rk$, then a largest
$r$-wise intersecting family is obtained by taking all $k$-subsets
containing a fixed element. For general $t$, $(r-1)n>rk-t$ and $0\leq i\leq (k-t)/(r-1)$, the \emph{Frankl family} is defined to be all $k$-subsets $F$ of $[n]$ with $|F\cap[t+ri]|\geq t+(r-1)i$. Frankl~\cite{Fthesis} conjectured that one of the families has maximum size among all $r$-wise $t$-intersecting families in $\binom{[n]}k$. The case $r=2$ is precisely the complete intersection theorem of Ahlswede
and Khachatrian~\cite{AK}. For $r\geq3$, the problem has proved
considerably more difficult and remains open in general; see \cite{Fwang,FWthree} for recent progress.

Similarly, a family $\Fc$ of subspaces is
\emph{$r$-wise $t$-intersecting} if
$\dim(F_1\cap\cdots\cap F_r)\geq t$ for all $F_1,\ldots,F_r\in\Fc$. A family of the first type in Theorem~\ref{thm:main} is called a
\emph{full $t$-star}. 
For $r\geq3$, Chowdhury and Patk\'os~\cite{CP} proved that every
$r$-wise intersecting family of maximum size in $\qb Vk$ is a
full $1$-star provided that $(r-1)n\geq rk$. For general $t$, the authors~\cite{LLW} recently showed that
full $t$-stars are the only extremal families for
$n\geq(rk-t)/(r-1)+t+1$. For results on $r$-wise intersection problems for vector spaces, we also refer the reader to~\cite{CLLW,XLZ}.

For smaller $n$, however, a full $t$-star need no longer
be extremal. Since any $r$ members of $\qb Vk$ intersect in
dimension at least $rk-(r-1)n$, the family $\qb Vk$ itself is $r$-wise $t$-intersecting whenever $(r-1)n\leq rk-t$. Thus the natural range for this
problem is $(r-1)n>rk-t$. For $0\leq i\leq(k-t)/(r-1)$, the vector space analogue
of the Frankl family consists of all $k$-subspaces meeting
a fixed $(t+ri)$-subspace in dimension at least $t+(r-1)i$. In particular, the case $i=0$ gives a full $t$-star.

Using shifting, we establish the complete
$r$-wise $t$-intersection theorem for vector spaces, which
determines all extremal families throughout this range.

\begin{theorem}\label{thm:wise}
	Let $r\geq3$, $n\geq k\geq t\geq1$ and $(r-1)n>rk-t$.
	Write $k-t=(r-1)j+\ell$ with $0\leq\ell\leq r-2$.
	Suppose that $\Fc\subseteq\qb Vk$ is an $r$-wise $t$-intersecting
	family of maximum size. Then:
	\begin{itemize}
		\item[\rm(i)] If $rk-(r-1)n<\max\{1,\ell\}$, then $\Fc$ consists of all $k$-subspaces containing a fixed $t$-subspace.
		\item[\rm(ii)] If $rk-(r-1)n\geq\max\{1,\ell\}$, then
		$\Fc$ consists of all $k$-subspaces meeting a fixed
		$(t+rj)$-subspace in dimension at least $t+(r-1)j$.
	\end{itemize}
\end{theorem}

\subsection{Counting subgraphs and homomorphisms}\label{sec:graph-intro}

We now apply our shifting technique for vector spaces to two
counting problems in extremal graph theory. In each case we
represent the objects to be counted by subspaces and then
use shifting to derive key properties of the original graph.

To state our results, we first recall two classical linear
orders on $\binom{[n]}d$. For distinct $A,B\in\binom{[n]}d$,
the \emph{lexicographic} and \emph{colexicographic} orders
are defined by
\[
A<_{\rm lex}B\ \Longleftrightarrow\ \min(A\triangle B)\in A
\quad\text{and}\quad
A<_{\rm colex}B\ \Longleftrightarrow\ \max(A\triangle B)\in B.
\]
For $0\leq m\leq\binom n2$, let $L_{n,m}$ and $C_{n,m}$ be the
\emph{lex graph} and the \emph{colex graph} on $[n]$ whose edges are
the first $m$ pairs in the respective orders.

The colexicographic order plays a central role in the classical
Kruskal--Katona theorem~\cite{KatonaKK,Kruskal}. We recall an equivalent formulation. Let $n\geq r>d\geq1$.
Among all families $\mathcal A\subseteq\binom{[n]}d$ of a given size,
an initial segment of the colexicographic order maximizes the number
of sets $R\in\binom{[n]}r$ with $\binom Rd\subseteq\mathcal A$. In particular, the case $d=2$ coincides with a classical result of Erd\H{o}s and Hanani~\cite{ErdosCliques}, who showed that among all graphs with $n$ vertices and $m$ edges, $C_{n,m}$ maximizes the
number of $r$-cliques.

A classical theme in extremal graph theory is to determine
the maximum number of copies or induced copies of a given
graph $H$ in a graph $G$ of prescribed order and size.  Here
\emph{copies} and \emph{induced copies} of $H$ in $G$ are,
respectively, subgraphs and induced subgraphs of $G$
isomorphic to $H$. One well-known problem in this area was posed by
Erd\H{o}s (see Alon~\cite{Alon}) as follows. Given a graph
$H$ without isolated vertices, how many copies of $H$ can
a graph with $m$ edges contain? Denote by $N(G,H)$ the
number of copies of $H$ in $G$ and write
\[
N(m,H)=\max_{|E(G)|=m}N(G,H).
\]
The Erd\H{o}s--Hanani theorem determines $N(m,K_r)$. For further results on this problem, we refer the reader
to~\cite{Alon,Alon86,KSWZ,Meir}. Weighted versions of such problems have also
attracted considerable attention
(see, e.g.,~\cite{BGLMMV,Bollobas76,Goodman85,LMR}).
Here one counts induced copies of several given graphs
and seeks to maximize a linear combination of these counts. 

Our first application is a sharp weighted extension of the
Erd\H{o}s--Hanani theorem. Let $K_r^-$ be the graph obtained
from $K_r$ by deleting one edge, and let $k_r(G)$ and
$k_r^-(G)$ denote the numbers of induced copies of $K_r$
and $K_r^-$ in $G$, respectively. For fixed $r$, how large can $\lambda\geq0$ be if the colex
graph $C_{n,m}$ is to maximize $k_r(G)+\lambda k_r^-(G)$
for every $n$ and $m$? Consider the graph $G$ obtained from $K_{r+1}$ by deleting
the three edges of a triangle. Then $k_r(G)=0$ and
$k_r^-(G)=3$. Since $G$ has $m=\binom r2+r-3$ edges,
$C_{r+1,m}$ consists of an $r$-clique and a vertex of
degree $r-3$. Thus $k_r(C_{r+1,m})=1$ and
$k_r^-(C_{r+1,m})=0$, so we must have $3\lambda\leq1$.
We show that for every $r\geq4$ this condition
is also sufficient.

\begin{theorem}\label{thm:weighted}
	Let $r\geq4$ be an integer and $0\leq\lambda\leq1/3$. If $G$ is a
	simple graph with $n$ vertices and $m$ edges, then
	\[
	k_r(G)+\lambda k_r^-(G)
	\leq k_r(C_{n,m})+\lambda k_r^-(C_{n,m}).
	\]
\end{theorem}

Taking $\lambda=0$ in Theorem~\ref{thm:weighted}, we recover the
Erd\H{o}s--Hanani theorem for $r\geq4$. Let us note that the restriction $r\geq4$
is necessary for $\lambda>0$. Indeed, when $m=\binom a2$,
the expression $k_3(G)+\lambda k_3^-(G)$ takes the values
$\lambda\binom m2$ and $\binom a3$ on $K_{1,m}$ and $C_{m+1,m}$,
respectively. For any fixed $\lambda>0$, the former exceeds
the latter for all sufficiently large $a$.

Returning to the problem of Erd\H{o}s, we determine $N(m,K_r^-)$ exactly for every $m$ and $r\geq4$ and show that the colex graph is again extremal. We note that the problem for $r=3$ is easy. Since a copy of $K_3^-$ is simply a pair of adjacent edges,
the star $K_{1,m}$ attains the trivial upper bound and yields $N(m,K_3^-)=\binom m2$. Suppose $r\geq4$. Since each non-induced copy of $K_r^-$ is obtained by deleting
an edge from a unique $r$-clique, we have
\begin{equation}\label{eq:copies}
	N(G,K_r^-)=\binom r2 k_r(G)+k_r^-(G).
\end{equation}
Taking $\lambda=1/\binom r2$ in Theorem~\ref{thm:weighted},
we obtain the following result.

\begin{maincorollary}\label{cor:minus}
	Let $r\geq4$ and write $m=\binom a2+b$ with $0\leq b<a$. Then
	\[
	N(m,K_r^-)=\binom r2\left(\binom ar+\binom b{r-1}\right)
	+(a-b)\binom b{r-2}.
	\]
	Moreover, for every $n$ with $\binom n2\geq m$, we have
	$N(m,K_r^-)=N(C_{n,m},K_r^-)$.
\end{maincorollary}

Corollary~\ref{cor:minus} also gives a natural analogue of
a classical theorem of Ahlswede and Katona~\cite{AKgraph}.
For $s\geq2$, two $s$-cliques are \emph{adjacent} if they
have exactly $s-1$ vertices in common. Just as a copy of
$K_3^-$ is a pair of adjacent edges, a copy of $K_{s+1}^-$
is the union of a unique unordered pair of adjacent
$s$-cliques. For $s=2$, Ahlswede and Katona proved that
among all graphs with $n$ vertices and $m$ edges, either
$L_{n,m}$ or $C_{n,m}$ maximizes the number of pairs of
adjacent edges. For $s\geq3$, Corollary~\ref{cor:minus} shows that the
colex graph $C_{n,m}$ always maximizes the number of
pairs of adjacent $s$-cliques.

In our second application, we consider the problem of
counting graph homomorphisms. Let $G$ be a simple graph and $H$ a graph in which loops are
allowed. A \emph{homomorphism} from $G$ to $H$ is a map
$f:V(G)\to V(H)$ such that $f(i)f(j)\in E(H)$ whenever
$ij\in E(G)$. Denote by $\hom(G,H)$ the number of such maps. Cutler and Radcliffe~\cite{CR} asked how large $\hom(G,H)$
can be when $H$ is fixed and $G$ ranges over all graphs
with $n$ vertices and $m$ edges. For $H=K_d$,
this reduces to the classical problem of maximizing the number
of proper $d$-colourings, posed independently by
Linial~\cite{Linial} and Wilf (see, e.g.,~\cite{Lazebnik,LPS}).

Graphs with a loop at every vertex arise naturally in statistical
physics. For a simple graph $H$, let $H^\circ$ denote the graph
obtained by adding a loop at each vertex of $H$. Then
$\hom(G,K_{1,2}^\circ)$ counts the configurations of the
Widom--Rowlinson model on $G$~\cite{CCPT}.
Since $\hom(G,K_d^\circ)=d^n$, the smallest connected graph with
a loop at each vertex for which the problem is nontrivial is
$K_{1,2}^\circ$.
Cutler and Radcliffe~\cite{CR} solved this case and later considered
the graph obtained from $K_{1,2}^\circ$ by deleting the loop at one
of its leaves~\cite{CRII}. They observed that in both cases
the extremal graphs resemble the lex graph for small $m$ and the
colex graph for large $m$, and asked how widespread this phenomenon
is.

We exhibit an infinite family of graphs $H$ with the following
property. For every choice of $n$ and $m$, the maximum is attained
by one of the two graphs $L_{n,m}$ and $C_{n,m}$. For a positive
integer $s$, fix a nondegenerate alternating bilinear form $\omega$
on $\mathbb F^{2s}$. Let $O_{q,s}$ be the graph on $\mathbb F_q^{2s}$
in which $x$ and $y$ are adjacent if and only if $\omega(x,y)=0$.
Every vertex has a loop and the zero vector is adjacent to every
vertex. In particular, $O_{2,1}\cong K_{1,3}^\circ$, since the
three nonzero vectors of $\mathbb F_2^2$ are pairwise nonorthogonal.

\begin{theorem}\label{thm:hom}
	Let $q$ be a prime power and $s\geq1$ an integer. If $G$ is a simple
	graph with $n$ vertices and $m$ edges, then
	\[
	\hom(G,O_{q,s})\leq
	\max\big\{\hom(L_{n,m},O_{q,s}),\hom(C_{n,m},O_{q,s})\big\}.
	\]
\end{theorem}

The case $O_{2,1}\cong K_{1,3}^\circ$ has a consequence for
subgraph counts. Let $b(G)$ denote the total number of
complete bipartite and complete tripartite subgraphs of $G$.
In Lemma~\ref{lem:plane} we show that
$\hom(\overline G,K_{1,3}^\circ)=3\cdot2^n-2+6b(G)$, where
$\overline G$ denotes the complement of $G$. Applying Theorem~\ref{thm:hom}
to $\overline G$ gives the following corollary, since taking
complements interchanges the lex and colex graphs up to isomorphism.

\begin{maincorollary}\label{cor:multipartite}
	If $G$ is a simple graph with $n$ vertices and $m$ edges, then
	\[
	b(G)\leq\max\{b(L_{n,m}),b(C_{n,m})\}.
	\]
\end{maincorollary}

\subsection{Organization of the paper}\label{sec:organization}
The rest of the paper is organized as follows. In Section~\ref{sec:shift},
we introduce our shifting technique for families of subspaces
and establish its basic properties. Section~\ref{sec:covers}
deals with the structure of shifted $r$-wise $t$-intersecting
families. We prove Theorems~\ref{thm:main} and~\ref{thm:katona}
in Section~\ref{sec:critical} and Theorem~\ref{thm:wise} in
Section~\ref{sec:wise}. We then turn to extremal graph theory.
Sections~\ref{sec:applications} and~\ref{sec:weighted} are
devoted to counting graph homomorphisms
(Theorem~\ref{thm:hom}) and weighted clique counts
(Theorem~\ref{thm:weighted}), respectively.
We outline both proofs in Section~\ref{sec:graph-outline}.
A common ingredient is a shifting result for alternating
multilinear forms established in Section~\ref{sec:vanish}.
Finally, in Section~\ref{sec:est}, we collect some technical
estimates used in Sections~\ref{sec:critical} and~\ref{sec:wise}.

\section{Shifting families of subspaces}\label{sec:shift}

We first recall the classical shifting operation for set
systems (see, e.g.,~\cite{Shifting,FTsurvey}).
Let $\mathcal A\subseteq 2^{[n]}$ and $1\leq i<j\leq n$.
For each $A\in\mathcal A$, define
\[
S_{ij}(A)=
\begin{cases}
	(A\setminus\{j\})\cup\{i\}
	&\text{if }A\cap\{i,j\}=\{j\}\text{ and }
	(A\setminus\{j\})\cup\{i\}\notin\mathcal A,\\
	A&\text{otherwise}.
\end{cases}
\]
Define the \emph{$(i,j)$-shift} of $\mathcal A$ by $S_{ij}(\mathcal A)=\{S_{ij}(A):A\in\mathcal A\}$. A family $\mathcal A\subseteq 2^{[n]}$ is \emph{shifted} if
$S_{ij}(\mathcal A)=\mathcal A$ for all $1\leq i<j\leq n$. It is well known that shifting preserves several important
properties of set families, including the size of a family and the $r$-wise $t$-intersection
property, and it does not increase the matching number.
Moreover, every family can be transformed into a shifted
family by a finite sequence of shifts.

\subsection{Shifting with respect to a hyperplane}\label{sec:hyperplane}

Let $\Fc$ be a family of subspaces of $V$. Fix a hyperplane
$H$ of $V$ and a vector $\alpha\in V\setminus H$. We define
an $(H,\alpha)$-shift of $\Fc$ in the following three steps.

\medskip\noindent\textbf{Step 1. Choosing the representatives.}
Let
\[
\Cc=\{F\in\Fc:F\nsubseteq H\text{ and }(F\cap H)+\Span\alpha\notin\Fc\}
\]
be the subfamily of $\Fc$ to be compressed. We partition $\Cc$ into
blocks according to $F\cap H$ and choose one representative from each
block. Denote this choice by $\beta$ and write $\beta_F$ for the
representative of the block containing $F\in\Cc$.

\medskip\noindent\textbf{Step 2. Representing subspaces by cosets.}
Every subspace $F$ of $V$ with $F\nsubseteq H$ meets the affine
hyperplane $\alpha+H$ in a coset of $F\cap H$. Translating this coset
by $-\alpha$ gives a coset of $F\cap H$ in $H$. Define
\[
\xi(F)=(F\cap(\alpha+H))-\alpha.
\]
\noindent\textbf{Step 3. Translating the cosets.}
If $F\in\Cc$, then $F\cap H=\beta_F\cap H$. Thus $\xi(F)$ and
$\xi(\beta_F)$ belong to the same quotient $H/(F\cap H)$. For
each $F\in\Fc$, put
\begin{equation}\label{eq:translation}
	S_{H,\alpha,\beta}(F)=
	\begin{cases}
		\Span{\xi(F)-\xi(\beta_F)+\alpha}&\text{if }F\in\Cc,\\[3pt]
		F&\text{if }F\notin\Cc,
	\end{cases}
\end{equation}
where the brackets denote the linear span in $V$. In particular,
the representative $\beta_F$ is sent to $(F\cap H)+\Span\alpha$.
Define an \emph{$(H,\alpha)$-shift} of $\Fc$ with respect to $\beta$ by
\[
S_{H,\alpha,\beta}(\Fc)=\{S_{H,\alpha,\beta}(F):F\in\Fc\}.
\]

For each $A\leq H$, denote by 
\begin{equation}\label{equdeffibre}
\mathcal B(A)=\{F\leq V:F\nsubseteq H\text{ and }F\cap H=A\}
\end{equation}
the \emph{fibre} over $A$. The map $\xi$ is a bijection from
$\mathcal B(A)$ to $H/A$. Indeed, for $F\in\mathcal B(A)$, the
coset $\alpha+\xi(F)$ spans $F$ since $A$ has codimension one in
$F$. Conversely, for any $C=x+A\in H/A$, the subspace
$\Span{\alpha+C}=A+\Span{\alpha+x}$ meets $\alpha+H$ in exactly
$\alpha+C$.

\begin{lemma}\label{lem:fibre}
	With the above notation, the following hold for every choice
	$\beta$ of representatives.
	\begin{itemize}
		\item[\rm(i)] The map $S_{H,\alpha,\beta}$ is a bijection from
		$\Fc$ to $S_{H,\alpha,\beta}(\Fc)$ and preserves both the
		dimension of each member and its intersection with $H$.
		In particular, $|S_{H,\alpha,\beta}(\Fc)|=|\Fc|$.
		
		\item[\rm(ii)] $|S_{H,\alpha,\beta}(\Fc)\cap\mathcal B(A)|
		=|\Fc\cap\mathcal B(A)|$ for every $A\leq H$.
		
		\item[\rm(iii)] If $A\leq H$ and
		$\Fc\cap\mathcal B(A)\ne\emptyset$, then
		$A+\Span\alpha\in S_{H,\alpha,\beta}(\Fc)$.
	\end{itemize}
\end{lemma}
\begin{proof}
	\textup{(i)} Fix $A\leq H$ with
	$\Fc\cap\mathcal B(A)\ne\emptyset$. If $A+\Span\alpha\in\Fc$, take it as $F_0$. Otherwise, $\Fc\cap\mathcal B(A)$ is a block of $\Cc$, and we take its representative as $F_0$. Since $\xi(A+\Span\alpha)=0$, it follows from
	\eqref{eq:translation} that $S_{H,\alpha,\beta}(F)\in\mathcal B(A)$ and $\xi(S_{H,\alpha,\beta}(F))=\xi(F)-\xi(F_0)$ for every $F\in\Fc\cap\mathcal B(A)$.
	Thus $S_{H,\alpha,\beta}(F)\cap H=A = F\cap H$ and
	$\dim S_{H,\alpha,\beta}(F)=\dim A+1=\dim F$. 
	
	Since $\xi$ is injective on $\mathcal B(A)$, the shift maps
	$\Fc\cap\mathcal B(A)$ injectively into $\mathcal B(A)$.
	As the fibres are pairwise disjoint and every member of $\Fc$
	contained in $H$ is fixed, the shift is injective on $\Fc$
	and hence bijective onto its image. 
	
	Next, (ii) follows from \textup{(i)} since
	$S_{H,\alpha,\beta}(F)\in\mathcal B(A)$ if and only if
	$F\in\mathcal B(A)$. For (iii), taking $F=F_0$ in the proof of \textup{(i)}, we have
	$\xi(S_{H,\alpha,\beta}(F_0))=0$ and so
	$S_{H,\alpha,\beta}(F_0)=A+\Span\alpha$.
\end{proof}

We now define shifted families of subspaces. Fix an ordered basis
$e_1,\ldots,e_n$ of $V$. For each hyperplane $H$ of $V$, define
\[
\alpha_H=e_i,\;\;\;\;\mbox{where}\;i=\min\{j\in[n]:e_j\notin H\}.
\]
The basis determines the flag
\[
E_0=\{0\}\quad\text{and}\quad
E_i=\Span{e_1,\ldots,e_i}\;\;\mbox{for}\;i=1,2,\ldots,n.
\]

\begin{definition}\label{def:shifted}
	A family $\Fc$ of subspaces of $V$ is \emph{shifted} with respect
	to $e_1,\ldots,e_n$ if
	\[
	S_{H,\alpha_H,\beta}(\Fc)=\Fc
	\]
	for every hyperplane $H$ of $V$ and every choice of $\beta$.
\end{definition}

\begin{lemma}\label{lem:fixed}
	For a family $\Fc$ of subspaces of $V$, the following are equivalent.
	\begin{itemize}
		\item[\rm(i)] $\Fc$ is shifted.
		\item[\rm(ii)] For every hyperplane $H$ of $V$, there is a choice of $\beta$
		such that $S_{H,\alpha_H,\beta}(\Fc)=\Fc$.
		\item[\rm(iii)] For every hyperplane $H$ of $V$ and every $F\in\Fc$
		with $F\nsubseteq H$, we have $(F\cap H)+\Span{\alpha_H}\in\Fc$.
	\end{itemize}
\end{lemma}
\begin{proof}
	Clearly \textup{(i)} implies \textup{(ii)}. Suppose \textup{(ii)}
	holds. For $F\nsubseteq H$ in $\Fc$, Lemma~\ref{lem:fibre} gives
	$(F\cap H)+\Span{\alpha_H}\in S_{H,\alpha_H,\beta}(\Fc)=\Fc$,
	proving \textup{(iii)}. Under \textup{(iii)}, the family $\Cc$ in
	Step~1 is empty for every pair $(H,\alpha_H)$, so \textup{(i)} holds.
\end{proof}

By Lemma~\ref{lem:fibre}, a single $(H,\alpha_H)$-shift ensures
condition \textup{(iii)} for the given hyperplane $H$. We next
obtain this condition for all hyperplanes simultaneously.

\begin{lemma}\label{lem:iteration}
	Fix an ordered basis $e_1,\ldots,e_n$ of $V$ and list the hyperplanes
	of $V$ as $H_1,\ldots,H_m$. Let $\Fc$ be a family of subspaces of $V$.
	Then we can transform $\Fc$ into a shifted family $\mathcal G$ by
	finitely many $(H_i,\alpha_{H_i})$-shifts, taking $i=1,\ldots,m$
	in cyclic order.
\end{lemma}
\begin{proof}
	By Lemma~\ref{lem:fixed}\,\textup{(ii)}, the family is shifted if it
	remains unchanged throughout a full round.
	It therefore suffices to show that the family changes only finitely
	many times.
	
	For a family $\mathcal A$ and $i\in[n]$, let
	$d_i(\mathcal A)=|\{F\in\mathcal A:e_i\in F\}|$. Suppose that an $(H,\alpha_H)$-shift takes
	$\mathcal A$ to $\mathcal A'\ne\mathcal A$ and that $\alpha_H=e_j$.
	For each $i<j$, we have $e_i\in H$, so
	$d_i(\mathcal A')=d_i(\mathcal A)$ by Lemma~\ref{lem:fibre}.
	If $F\in\mathcal A$ contains $e_j$, then $F=(F\cap H)+\Span{e_j}$,
	so the shift fixes $F$. Since $\mathcal A'\ne\mathcal A$, the subfamily
	$\Cc$ in Step~1 is nonempty. For any $G\in\Cc$, we have
	$(G\cap H)+\Span{e_j}\in\mathcal A'\setminus\mathcal A$
	by Lemma~\ref{lem:fibre} and the definition of $\Cc$.
	Hence $d_j(\mathcal A')>d_j(\mathcal A)$.
	
	Thus each change in the family strictly increases
	$(d_1(\mathcal A),\ldots,d_n(\mathcal A))$ in lexicographic order.
	Since $d_i(\mathcal A)\in\{0,\ldots,|\Fc|\}$ for all $i$,
	only finitely many changes are possible.
\end{proof}

In the proof of Lemma~\ref{lem:iteration} we were free to choose
the representatives at each step. We now show how to choose them
so that none of the dimensions $\dim(F\cap E_s)$ decreases. Fix a hyperplane $H$ of $V$. For $F\nsubseteq H$, let
\[
\rho_H(F)=\min\{s\in[n]:F\cap E_s\nsubseteq H\}.
\]
Thus $\rho_H(F)$ is the first index $s$ for which $E_s$ contains
a vector of $F$ outside $H$.

\begin{proposition}\label{prop:representatives}
	Let $\Fc$ be a family of subspaces of $V$ and put $S=S_{H,\alpha_H,\beta}$.
	Then
	\[
	\dim(S(F)\cap E_s)\geq\dim(F\cap E_s)
	\;\;\text{ for all }F\in\Fc\text{ and }s\in[n]
	\]
	if and only if in each block of $\Cc$ the representative minimizes
	$\rho_H$ over that block.
\end{proposition}
\begin{proof}
	For $F\nsubseteq H$, put $A=F\cap H$ and $a=\rho_H(F)$.
	Since $A$ has codimension one in $F$ and $F\cap E_s\subseteq H$
	precisely when $s<a$,
	\begin{equation}\label{eq:rho}
		\dim(F\cap E_s)=\dim(A\cap E_s)+\mathbf{1}_{s\geq a}.
	\end{equation}
	The shift $S$ fixes every member of $\Fc\setminus\Cc$, so we may
	assume that $F\in\Cc$. By Lemma~\ref{lem:fibre}, $S(F)\nsubseteq H$
	and $S(F)\cap H=A$. Applying \eqref{eq:rho} to $F$ and $S(F)$, we see
	that the required inequality holds automatically for $s<a$ and is
	equivalent to $\rho_H(S(F))\leq s$ for $s\geq a$. Thus it holds for
	all $s\in[n]$ if and only if $\rho_H(S(F))\leq a$.
	
	For any $X\nsubseteq H$, we have $\rho_H(X)\leq a$ if and only
	if $X\cap(\alpha_H+H)$ meets $E_a$, since every vector outside $H$
	can be scaled to lie in $\alpha_H+H$. In particular, we may choose
	$u\in F\cap E_a\cap(\alpha_H+H)$. By \eqref{eq:translation} and the identity
	$\xi(F)=(u-\alpha_H)+A$, the map $v\mapsto\alpha_H+u-v$ is a bijection
	from $\beta_F\cap(\alpha_H+H)$ onto $S(F)\cap(\alpha_H+H)$. Since
	$E_a\nsubseteq H$, it contains $\alpha_H$, the first basis vector
	outside $H$. As $\alpha_H+u\in E_a$, we have $v\in E_a$ if and only
	if $\alpha_H+u-v\in E_a$. Hence $\rho_H(S(F))\leq a$ if and only if $\rho_H(\beta_F)\leq a$.  
	Since $a=\rho_H(F)$, the required inequalities hold for all members
	of a block if and only if its representative minimizes $\rho_H$ on
	that block.
\end{proof}

With this choice of representatives, \eqref{eq:rho} shows that
for $F\nsubseteq H$ the dimension of the intersection with $E_s$
increases by one precisely for $\rho_H(S(F))\leq s<\rho_H(F)$
and is unchanged otherwise. Making this choice at every step of
Lemma~\ref{lem:iteration} and composing the bijections in
Lemma~\ref{lem:fibre}, we obtain a shifted family $\mathcal G$ and
a dimension-preserving bijection $\varphi:\Fc\to\mathcal G$ such that
\[
\dim(\varphi(F)\cap E_s)\geq\dim(F\cap E_s)
\;\;\;\;\mbox{for all}\;\;F\in\Fc\text{ and }s\in[n].
\]

\section{Shifted intersecting families}\label{sec:covers}

In this section, we establish several important properties for shifted $r$-wise $t$-intersecting families. Throughout this and the next two sections, we fix an ordered basis $e_1,e_2,\ldots,e_n$ of $V$, and set $E_0=\{0\}$ and 
\[
E_i=\Span{e_1,\ldots,e_i}\;\;\;\;\mbox{for}\;i=1,2,\ldots,n.
\]

For $n\geq t+ri$, define the following analogue of the Frankl family:
\begin{equation}\label{equdefFranklfamily}
	\mathcal A_i(n,k,r,t)=
	\left\{F\in\qb Vk:\dim(F\cap E_{t+ri})\geq t+(r-1)i\right\}.
\end{equation}
We also define
\begin{equation}\label{equdefFranklfamily*}
	\mathcal A_i^*(n,k,r,t)=
	\left\{F\in\qb Vk:\dim(F\cap E_{t+ri})=t+(r-1)i\right\}.
\end{equation}
When there is no danger of confusion, we often write
$\mathcal A_i(t)$ and $\mathcal A_i^*(t)$, respectively.

Clearly, each $\mathcal A_i(t)$ is $r$-wise $t$-intersecting. Moreover, each of them is shifted. To see this, fix a hyperplane $H$ and choose the
representatives as in Proposition~\ref{prop:representatives}.
Since $\dim(F\cap E_{t+ri})$ cannot decrease, the shift maps
$\mathcal A_i(t)$ into itself, and hence onto itself by
Lemma~\ref{lem:fibre}. Thus it is shifted from Lemma~\ref{lem:fixed}\,\textup{(ii)}.

We begin with proving that shifting preserves the property of $r$-wise $t$-intersection.
\begin{lemma}\label{cor:intersection}
If $\Fc$ is an $r$-wise $t$-intersecting
	family of subspaces of $V$, then so is every $(H,\alpha)$-shift
	of $\Fc$.
\end{lemma}

\begin{proof}
	Fix a choice $\beta$ of representatives and let
	$F_1,\ldots,F_r\in\Fc$.
	For each $i\in[r]$, put $F_i'=S_{H,\alpha,\beta}(F_i)$
	and $A_i=F_i\cap H$.
	By Lemma~\ref{lem:fibre}\,\textup{(i)}, $F_i'\cap H=A_i$.
	Put $D=\bigcap_{i=1}^r A_i$.
	Since $H$ is a hyperplane and $\Fc$ is $r$-wise
	$t$-intersecting, we have
	\[
	\dim D
	=\dim\left(\left(\bigcap_{i=1}^r F_i\right)\cap H\right)
	\geq\dim\left(\bigcap_{i=1}^r F_i\right)-1
	\geq t-1.
	\]
	As $D\leq\bigcap_i F_i'$, we may assume that $\dim D=t-1$.
	It remains to show that $\bigcap_i F_i'\nsubseteq H$.
	
	Since $\dim\bigcap_i F_i\geq t$, we have
	$\bigcap_i F_i\nsubseteq H$ and so
	$\Fc\cap\mathcal B(A_i)\ne\emptyset$ for every $i\in[r]$.
	By Lemma~\ref{lem:fibre}\,\textup{(i)} and \textup{(iii)},
	for each $i\in[r]$, there is a unique
	$G_i\in\Fc\cap\mathcal B(A_i)$ such that
	$S_{H,\alpha,\beta}(G_i)=A_i+\Span\alpha$.
	Since $\dim\bigcap_i G_i\geq t$ and
	$(\bigcap_i G_i)\cap H=D$, we also have
	$\bigcap_i G_i\nsubseteq H$.
	Thus, by Step~2, we may choose $x,y\in H$ such that $\alpha+x\in\bigcap_{i=1}^r F_i$ and $\alpha+y\in\bigcap_{i=1}^r G_i$.
	
	For each $i\in[r]$, by \eqref{eq:translation}, the same
	translation of $H/A_i$ sends $\xi(G_i)=y+A_i$ to zero
	and $\xi(F_i)=x+A_i$ to $\xi(F_i')$.
	Hence $\xi(F_i')=(x-y)+A_i$ for all $i\in[r]$, and so $\alpha+x-y\in(\bigcap_i F_i')\setminus H$,
	as required.
\end{proof}

Combining Lemmas~\ref{lem:fibre} and~\ref{lem:iteration} with Lemma~\ref{cor:intersection}, we obtain the following.

\begin{corollary}\label{cor:iteration}
 Every $r$-wise $t$-intersecting family
	$\Fc$ of subspaces of $V$ can be transformed by a sequence of shifts
	into a shifted $r$-wise $t$-intersecting family $\mathcal G$ with $\left|\mathcal G\cap\qb Vk\right|=\left|\Fc\cap\qb Vk\right|$ for $k=1,2,\ldots,n.$
\end{corollary}

We now show how the flag $E_0<E_1<\cdots<E_n$ determines whether
a shifted family is $r$-wise $t$-intersecting. It is routine to check that 
\begin{equation}\label{eq:flagbound}
	\dim\Bigl(E_s\cap\bigcap_{a=1}^r F_a\Bigr)
	\geq\sum_{a=1}^r\dim(F_a\cap E_s)-(r-1)s\;\;\;\;\mbox{for all}\;\;F_1,\ldots,F_r\leq V.
\end{equation}
If the right-hand side is at least $t$ for some $s$, then
$\dim\bigcap_{a=1}^r F_a\geq t$. For shifted families we have
the following converse.

\begin{lemma}\label{lem:flag}
Let $\Fc$ be a shifted family of subspaces of $V$. Then $\Fc$ is $r$-wise $t$-intersecting if and
	only if for every $F_1,\ldots,F_r\in\Fc$ there exists 
	$s\in[t,n]$ such that
	\[
	\sum_{a=1}^r\dim(F_a\cap E_s)=(r-1)s+t.
	\]
\end{lemma}
\begin{proof}
	Sufficiency follows directly from \eqref{eq:flagbound}. Now suppose that $\Fc$
	is $r$-wise $t$-intersecting. For $F_1,\ldots,F_r\in\Fc$ put
	\[
	D_s=\sum_{a=1}^r\dim(F_a\cap E_s)-(r-1)s
	\;\;\;\;\mbox{for}\;\;s=0,1,\ldots,n.
	\]
	As we pass from $E_{s-1}$ to $E_s$, each of the $r$ dimensions
	$\dim(F_a\cap E_s)$ increases by at most one. Hence
	$D_s-D_{s-1}\leq1$, with equality precisely when all $r$ dimensions
	increase.
	It suffices to show that $D_s\geq t$ for some $s$. Indeed, if $s$
	is the least such integer, then $s\geq t$ since $D_s\leq s$.
	By the minimality of $s$, we have $D_{s-1}\leq t-1$ and so
	$t\leq D_s\leq D_{s-1}+1\leq t$.
	
	Suppose, for a contradiction, that some $r$-tuple satisfies
	$D_s<t$ for every $s$. Among all such tuples, choose
	$(F_1,\ldots,F_r)$ to maximize $\sum_{s=0}^n D_s$.
	Since $\dim\bigcap_{a=1}^r F_a\geq t$, the dimension of
	$E_s\cap\bigcap_{a=1}^r F_a$ increases at least $t$ times as $s$
	runs from $0$ to $n$. At each such step, all $r$ dimensions
	$\dim(F_a\cap E_s)$ increase and so $D_s-D_{s-1}=1$. The indices
	$s$ for which $D_s-D_{s-1}=1$ cannot form an initial segment of
	$[n]$, for otherwise $D_t=D_0+t=t$.
	Thus for some $1\leq j<n$ we have
	\[
	D_j\leq D_{j-1}\quad\text{and}\quad D_{j+1}=D_j+1.
	\]
	Since $D_j\leq D_{j-1}$, we have $F_a\cap E_j=F_a\cap E_{j-1}$
	for some $a\in[r]$, say $a=1$.
	As $D_{j+1}=D_j+1$, we may choose $x\in(F_1\cap E_{j+1})\setminus E_j$.
	
	We shall replace $F_1$ in the tuple by another member of $\Fc$
	so as to increase $D_j$ by one while leaving all other $D_s$
	unchanged. Since $e_j$ and $x$ are independent
	modulo $E_{j-1}$, there is a linear functional $\varphi$ on $V$
	vanishing on $E_{j-1}$ with $\varphi(e_j)=\varphi(x)=1$.
	Put $H=\ker\varphi$. Then $E_{j-1}\leq H$, $\alpha_H=e_j$ and
	$x\in F_1\setminus H$. Since $\Fc$ is shifted, it follows from
	Lemma~\ref{lem:fixed}\,\textup{(iii)} that
	\[
	G=(F_1\cap H)\oplus\Span{e_j}\in\Fc.
	\]
	For $s<j$, we have $G\cap E_s=F_1\cap E_s$ since $E_s\leq H$.
	For $s=j$, it follows from $F_1\cap E_j=F_1\cap E_{j-1}\leq H$
	that $G\cap E_j=(F_1\cap E_j)\oplus\Span{e_j}$.
	For $s>j$, $x\in(F_1\cap E_s)\setminus H$ and so
	$\dim(G\cap E_s)=\dim(F_1\cap H\cap E_s)+1=\dim(F_1\cap E_s)$.
	Since $D_j+1=D_{j+1}<t$, the new tuple $(G,F_2,\ldots,F_r)$
	still satisfies $D_s<t$ for every $s$. The sum $\sum_{s=0}^n D_s$
	has increased by one, contrary to the choice of $(F_1,\ldots,F_r)$.
\end{proof}

For a uniform family we can take all the intersections in a
fixed subspace of $V$.

\begin{corollary}\label{cor:uniform}
	Let $\Fc\subseteq\qb Vk$ be shifted and $r$-wise $t$-intersecting. Put $j=\lfloor(k-t)/(r-1)\rfloor$.
	If $n\geq k+j$, then
	\[
	\dim\Bigl(E_{k+j}\cap\bigcap_{a=1}^r F_a\Bigr)\geq t
	\;\;\;\;\mbox{for all}\;\;F_1,\ldots,F_r\in\Fc.
	\]
\end{corollary}
\begin{proof}
	For $F_1,\ldots,F_r\in\Fc$ choose $s$ by Lemma~\ref{lem:flag}.
	Since $(r-1)s+t=\sum_{a=1}^r\dim(F_a\cap E_s)\leq rk$,
	we have $s\leq k+j$. The result now follows from
	\eqref{eq:flagbound} and $E_s\leq E_{k+j}$.
\end{proof}

The following lemma
is the vector space analogue of a classical property of shifted $r$-wise
$t$-intersecting set families (see, e.g.,~\cite{Fwang}).

\begin{lemma}\label{lemmacover}
Let $\Fc\subseteq\qb Vk$ be shifted and $r$-wise $t$-intersecting. Then for every $F\in\Fc$, there exists $i\geq0$ with
$n\geq t+ri$ such that
\[
\dim(F\cap E_{t+ri})=t+(r-1)i.
\]
Moreover, if $n\geq k+j$, where $j=\lfloor(k-t)/(r-1)\rfloor$, then
	\begin{equation}\label{eq:cover}
		\Fc\subseteq\bigcup_{i=0}^j\mathcal A_i^*(t)
		\subseteq\bigcup_{i=0}^j\mathcal A_i(t).
	\end{equation}
\end{lemma}
\begin{proof}
Fix $F\in\Fc$. Applying Lemma~\ref{lem:flag} to $r$ copies
of $F$, we obtain $r\dim(F\cap E_s)=(r-1)s+t$ for some
$s\in[t,n]$. Thus $r$ divides $s-t$. Writing $s=t+ri$,
we obtain $\dim(F\cap E_{t+ri})=t+(r-1)i$.

Suppose now that $n\geq k+j$. Since $t+rj\leq k+j\leq n$, both $\mathcal A_i(t)$ and
	$\mathcal A_i^*(t)$ are well defined for all $0\leq i\leq j$. The index $i$ obtained above satisfies $t+(r-1)i\leq k$
	and hence $i\leq j$. Thus $F\in\mathcal A_i^*(t)
	\subseteq\mathcal A_i(t)$, proving \eqref{eq:cover}.
\end{proof}

The index $i$ in \eqref{eq:cover} may depend on $F$. After deleting
$\bigcup_{i=0}^j\mathcal A_i(t+1)$, we see that any $r$ remaining members have
a common index.

\begin{lemma}\label{lem:common}
	Let $\Fc\subseteq\qb Vk$ be shifted and $r$-wise $t$-intersecting
	with $(r-1)n>rk-t$. Put $j=\lfloor(k-t)/(r-1)\rfloor$.
	If $F_1,\ldots,F_r\in\Fc\setminus\bigcup_{i=0}^j\mathcal A_i(t+1)$,
	then for some $0\leq i\leq j$ we have
	$F_1,\ldots,F_r\in\mathcal A_i^*(t)$.
\end{lemma}
\begin{proof}
	Since $F_a\notin\bigcup_{i=0}^j\mathcal A_i(t+1)$, we have
	\[
	r\dim(F_a\cap E_s)\leq(r-1)s+t
	\;\;\;\;\mbox{for all}\;\;a\in[r]\text{ and }s\in[n].
	\]
	Indeed, if the inequality fails for some $a$, take the least $s$
	for which it fails. Since $r\dim(F_a\cap E_s)-(r-1)s$ increases
	by at most one at each step, we have $r\dim(F_a\cap E_s)=(r-1)s+t+1$.
	Put $i=s-\dim(F_a\cap E_s)$. Then $s=t+1+ri$ and
	$\dim(F_a\cap E_s)=t+1+(r-1)i\leq k$. 
	Thus $i\leq j$ and $F_a\in\mathcal A_i(t+1)$, a contradiction.
	
	Now we choose $s$ by Lemma~\ref{lem:flag}. It follows that
	\[
	\sum_{a=1}^r\bigl((r-1)s+t-r\dim(F_a\cap E_s)\bigr)=0.
	\]
	All summands are nonnegative, so each is zero. Hence
	$i=(s-t)/r$ is an integer and $\dim(F_a\cap E_{t+ri})=t+(r-1)i$
	for every $a\in[r]$.
\end{proof}

For Theorems~\ref{thm:main} and~\ref{thm:wise}, we shall first show
that every shifted family of maximum size is a Frankl family.
To characterize equality for arbitrary families we need to recover
the original family by reversing the shifts one at a time.
We use the following fact here and in Section~\ref{sec:critical}.

\begin{lemma}\label{lem:complement}
	Any two subspaces of the same dimension in a finite-dimensional
	vector space have a common complement.
\end{lemma}
\begin{proof}
	Let the two subspaces be $U$ and $W$. Extend a basis of $U\cap W$
	to bases of $U$ and $W$ by adjoining $u_1,\ldots,u_b$ and
	$w_1,\ldots,w_b$, respectively. The vectors $u_i+w_i$, $i\in[b]$,
	span a complement of both $U$ and $W$ in $U+W$. Adjoining any
	complement of $U+W$ in the ambient space gives the result.
\end{proof}

We show that if the shifted family consists of all $k$-spaces
meeting a fixed space $W$ in dimension at least $t+(r-1)c$,
then the same description holds before the shift, possibly with
a different space $W'$ of the same dimension. For $W\leq V$ and $u\leq k$, put
\[
\mathcal H(W,u)=\left\{F\in\qb Vk:\dim(F\cap W)\geq u\right\}.
\]
\begin{lemma}\label{lem:inverse}
	Let $r\geq2$, $n\geq k\geq t\geq1$ and $(r-1)n>rk-t$, and let $c$ satisfy  $t+(r-1)c\leq k$. Let $H$ be a hyperplane of $V$ and let $\alpha\in V\setminus H$.
	Suppose that $\Fc\subseteq\qb Vk$ is $r$-wise $t$-intersecting, and for some choice $\beta$ of representatives and some $W\in\qb V{t+rc}$ we have $S_{H,\alpha,\beta}(\Fc)=\mathcal H(W,t+(r-1)c)$. Then $\Fc=\mathcal H(W',t+(r-1)c)$ for some $W'\in\qb V{t+rc}$.
\end{lemma}

\begin{proof}
	Write $S=S_{H,\alpha,\beta}$. Suppose first that $W\leq H$.
	For every $F\in\Fc$, we have $S(F)\cap H=F\cap H$ by
	Lemma~\ref{lem:fibre} and so $S(F)\cap W=F\cap W$.
	Hence $\Fc\subseteq\mathcal H(W,t+(r-1)c)=S(\Fc)$,
	with equality since $|\Fc|=|S(\Fc)|$.
	Thus we may take $W'=W$.
	
	Suppose now that $W\nsubseteq H$ and put $W_0=W\cap H$.
	Since $\Fc$ and $S(\Fc)$ agree on the $k$-spaces contained in $H$,
	we seek $W'$ with $W'\cap H=W_0$, say
	$W'=W_0+\Span{\alpha+z}$ for some $z\in H$.
	Let $A\in\qb H{k-1}$ and $F=A+\Span{\alpha+x}$ with $x\in H$.
	Since $H$ is a hyperplane and $F\cap W\cap H=A\cap W_0$,
	$\dim(F\cap W)$ is either $\dim(A\cap W_0)$ or $\dim(A\cap W_0)+1$.
	Thus $\mathcal B(A)$ is either contained in $S(\Fc)$ or disjoint
	from it unless $A\in\mathcal D$, where
	\[
	\mathcal D=\left\{A\in\qb H{k-1}:\dim(A\cap W_0)=t+(r-1)c-1\right\}.
	\]
	
	For $A\in\mathcal D$, we have $F\in S(\Fc)$ if and only if
	$F\cap W$ contains a vector outside $H$. This is equivalent to
	$(x+A)\cap\xi(W)\ne\emptyset$ and so holds precisely when $x\in A+\xi(W)$.
	Put
	\begin{equation}\label{eq:coset}
		X_A=\{x\in H:A+\Span{\alpha+x}\in\Fc\}
		=\bigcup_{F\in\Fc\cap\mathcal B(A)}\xi(F).
	\end{equation}
	By \eqref{eq:translation}, $S$ translates all the cosets in
	\eqref{eq:coset} by the same element of $H/A$, possibly zero.
	Thus $X_A$ is a translate of $A+\xi(W)$. Since $\xi(W)$ is a coset of
	$W_0$, it follows that $X_A$ is a coset of $A+W_0$.
	Since $A+\xi(W')=z+A+W_0$, we have $X_A=A+\xi(W')$ if and only if
	$z\in X_A$. It therefore suffices to show that $\bigcap_{A\in\mathcal D} X_A\ne\emptyset$.
	
	For $L\leq Y$, write $L^\circ=\{\varphi\in Y^*:\varphi|_L=0\}$
	for the annihilator of $L$. Put $U=W_0^\circ\leq H^*$ and, for
	$A\in\mathcal D$, put
	\[
	B_A=(A+W_0)^\circ\leq U
	\qquad\text{and}\qquad
	D_A=(A\cap W_0)^\circ\leq W_0^*.
	\]
	Since $\dim W_0=t+rc-1$, we have
	$\dim D_A=\dim W_0-\dim(A\cap W_0)=c$.
	
	\begin{claim}\label{cl:localcosets}
		Let $A_1,\ldots,A_r\in\mathcal D$. If $B_{A_1}+\cdots+B_{A_r}=U$
		and the sum $D_{A_1}+\cdots+D_{A_r}$ is direct, then
		$\bigcap_{i=1}^r X_{A_i}\ne\emptyset$.
	\end{claim}
	\begin{claimproof}
		Since $B_{A_1}+\cdots+B_{A_r}=U$, taking common kernels in $H$
		gives $\bigcap_i(A_i+W_0)=W_0$.
		In particular, $\bigcap_i A_i\leq W_0$. The common kernel of
		$D_{A_1}+\cdots+D_{A_r}$ in $W_0$ is therefore
		$\bigcap_i(A_i\cap W_0)=\bigcap_i A_i$.
		Since this sum is direct, we have
		\[
		\dim\bigcap_{i=1}^r A_i
		=\dim W_0-\dim(D_{A_1}+\cdots+D_{A_r})
		=\dim W_0-rc=t-1.
		\]
		
		For each $i\in[r]$, we have $X_{A_i}\ne\emptyset$ and so, by
		\eqref{eq:coset}, we may choose $F_i\in\Fc\cap\mathcal B(A_i)$.
		Put $G=\bigcap_{i=1}^r F_i$. Since $F_i\cap H=A_i$ for each $i\in[r]$
		and $\Fc$ is $r$-wise $t$-intersecting, we have
		\[
		\dim(G\cap H)=\dim\bigcap_i A_i=t-1<t\leq\dim G.
		\]
		Thus $G\nsubseteq H$ and so, by the definition of $\xi$,
		\[
		\emptyset\ne\xi(G)=\bigcap_{i=1}^r\xi(F_i)
		\subseteq\bigcap_{i=1}^r X_{A_i}.\qedhere
		\]
	\end{claimproof}
	
	Put $d=\dim U=n-t-rc$ and $m=n-k-c$. For each $A\in\mathcal D$,
	we have $\dim(A+W_0)=\dim A+c=k+c-1$ and so $\dim B_A=m$. By hypothesis,
	$d-m=k-t-(r-1)c\geq0$ and $rm-d=(r-1)n-rk+t>0$.
	Hence 
	\begin{equation}\label{eq:addbudget}
		1\leq m\leq d \qquad\text{and}\qquad d+1\leq rm.
	\end{equation}
	
	We may prescribe $B_A$ and $D_A$ independently. Indeed, let $B$ be
	an $m$-space in $U$ and $D$ a $c$-space in $W_0^*$. Let $P$ and $Q$
	be their common kernels in $H$ and $W_0$, respectively.
	Then $\dim P=k+c-1$ and $\dim Q=\dim W_0-c=t+(r-1)c-1$.
	Since $B\leq U=W_0^\circ$, we have $Q\leq W_0\leq P$.
	Write $P=W_0\oplus L$ and put $A=Q\oplus L$.
	Then $A\cap W_0=Q$, $A+W_0=P$ and $\dim A=\dim P-c=k-1$.
	Thus $A\in\mathcal D$, $B_A=B$ and $D_A=D$.
	
	To find a point in $\bigcap_{A\in\mathcal D}X_A$, we describe each
	$X_A$ as the solution set of a system of linear equations.
	For each $A\in\mathcal D$, $X_A$ is a coset of $A+W_0$, the common
	kernel of $B_A$. Thus each $\varphi\in B_A$ takes a constant value
	$\lambda_A(\varphi)$ on $X_A$, and for $x\in H$ we have
	\[
	x\in X_A\quad\Longleftrightarrow\quad
	\varphi(x)=\lambda_A(\varphi)\;\;\;\mbox{for all}\;\;\varphi\in B_A.
	\]
	In particular, if $X_A\cap X_{A'}\ne\emptyset$, then
	$\lambda_A$ and $\lambda_{A'}$ agree on $B_A\cap B_{A'}$.
	
	\begin{claim}\label{cl:consistentvalues}
		For all $A,A'\in\mathcal D$ and $\varphi\in B_A\cap B_{A'}$,
		we have $\lambda_A(\varphi)=\lambda_{A'}(\varphi)$.
	\end{claim}
	\begin{claimproof}
		By the preceding observation, it suffices to find $A_2\in\mathcal D$
		such that $\varphi\in B_{A_2}$ and $X_{A_2}$ meets both $X_A$ and $X_{A'}$.
		
		By Lemma~\ref{lem:complement}, $U=B_A\oplus C=B_{A'}\oplus C$
		for some $C\leq U$.
		Then $\dim C+1=d-m+1\leq(r-1)m$ by \eqref{eq:addbudget}.
		Distribute $\varphi$ and a basis of $C$ among $r-1$ possibly empty
		groups of size at most $m$, with $\varphi$ in the first group.
		Extend their spans to $m$-spaces $B_2,\ldots,B_r$ in $U$, respectively.
		Then $\varphi\in B_2$. Since $C\leq B_2+\cdots+B_r$, we have
		\[
		B_A+B_2+\cdots+B_r=B_{A'}+B_2+\cdots+B_r=U.
		\]
		
		Again by Lemma~\ref{lem:complement}, $W_0^*=D_A\oplus C_0=D_{A'}\oplus C_0$
		for some $C_0\leq W_0^*$. Since $\dim C_0=t+(r-1)c-1\geq(r-1)c$,
		we may choose $c$-spaces $D_2,\ldots,D_r$ with
		$D_2\oplus\cdots\oplus D_r\leq C_0$. Then both $D_A+D_2+\cdots+D_r$ and $D_{A'}+D_2+\cdots+D_r$
		are direct sums.
		
		For $2\leq i\leq r$, choose $A_i\in\mathcal D$ with
		$B_{A_i}=B_i$ and $D_{A_i}=D_i$. Applying Claim~\ref{cl:localcosets}
		to $(A,A_2,\ldots,A_r)$ and $(A',A_2,\ldots,A_r)$, we see that
		$X_{A_2}$ meets both $X_A$ and $X_{A'}$. Since
		${\varphi\in B_2=B_{A_2}}$, we have $\lambda_A(\varphi)=\lambda_{A_2}(\varphi)=\lambda_{A'}(\varphi)$.\qedhere
	\end{claimproof}
	
	Since $1\leq m\leq d$ and every $m$-space of $U$ is of the form $B_A$,
	we have ${U=\bigcup_{A\in\mathcal D}B_A}$. By Claim~\ref{cl:consistentvalues}, there is a function
	$\lambda:U\to\mathbb F_q$ such that $\lambda|_{B_A}=\lambda_A$
	for every $A\in\mathcal D$. At this point we do not assume that $\lambda$ is linear.
	
	Let $\varphi_1,\ldots,\varphi_d$ be a basis of $U=W_0^\circ$.
	The linear map $x\mapsto(\varphi_1(x),\ldots,\varphi_d(x))$ from
	$H$ to $\mathbb F_q^d$ has kernel $W_0$
	and hence rank $\dim H-\dim W_0=d$. Thus the system
	\[
	\varphi_j(x)=\lambda(\varphi_j),\;j=1,\ldots,d
	\]
	has a solution $z\in H$, and its solution set is $z+W_0$.
	
	To show that $z\in\bigcap_{A\in\mathcal D}X_A$, we fix an arbitrary
	$\varphi\in U$ and prove that $\varphi(z)=\lambda(\varphi)$.
	Since $\varphi$ is constant on $z+W_0$, it suffices to find a solution
	$x$ of the preceding system that also satisfies $\varphi(x)=\lambda(\varphi)$.
	
	Since $d+1\leq rm$ by \eqref{eq:addbudget}, we may distribute
	$\varphi_1,\ldots,\varphi_d,\varphi$ among $r$ possibly empty groups
	of size at most $m$. Extend their spans to $m$-spaces
	$B_1,\ldots,B_r$ in $U$, respectively. Then $\{\varphi_1,\ldots,\varphi_d,\varphi\}\subseteq\bigcup_{i=1}^r B_i$, and so $B_1+\cdots+B_r=U$. Since $\dim W_0^*=t+rc-1\geq rc$, we may choose $c$-spaces
	$D_1,\ldots,D_r$ with $D_1\oplus\cdots\oplus D_r\leq W_0^*$.
	For each $i\in[r]$, choose $A_i\in\mathcal D$ with $B_{A_i}=B_i$
	and $D_{A_i}=D_i$.
	
	By Claim~\ref{cl:localcosets}, we may take $x\in\bigcap_{i=1}^r X_{A_i}$.
	For each $i\in[r]$ and $\psi\in B_i=B_{A_i}$, we have
	$\psi(x)=\lambda_{A_i}(\psi)=\lambda(\psi)$. In particular, $\varphi_j(x)=\lambda(\varphi_j)$ for $1\leq j\leq d$, and $\varphi(x)=\lambda(\varphi)$. 
	By the first $d$ equations, $x\in z+W_0$ and so
	$\varphi(z)=\varphi(x)=\lambda(\varphi)$.
	Since $\varphi\in U$ was arbitrary, we have
	$\psi(z)=\lambda(\psi)=\lambda_A(\psi)$ for every $A\in\mathcal D$
	and $\psi\in B_A$. Hence $z\in\bigcap_{A\in\mathcal D}X_A$.
	
	Put $W'=W_0+\Span{\alpha+z}$. Then $\dim W'=t+rc$ and $W'\cap H=W_0$.
	For each $A\in\mathcal D$, the coset $X_A$ defined in \eqref{eq:coset}
	contains $z$ and so $X_A=z+A+W_0=A+\xi(W')$.
	Thus, for $F=A+\Span{\alpha+x}$ with $x\in H$, we have
	\[
	F\in\Fc\quad\Longleftrightarrow\quad x\in X_A
	\quad\Longleftrightarrow\quad x\in A+\xi(W')
	\quad\Longleftrightarrow\quad F\in\mathcal H(W',t+(r-1)c).
	\]
	For $A\in\qb H{k-1}\setminus\mathcal D$, the families $S(\Fc)$ and
	$\mathcal H(W',t+(r-1)c)$ either both contain $\mathcal B(A)$
	or are both disjoint from it, since $W\cap H=W'\cap H$.
	By Lemma~\ref{lem:fibre}, $S$ preserves the number of members in each
	fibre and so $\Fc$ and $\mathcal H(W',t+(r-1)c)$ agree on
	$\mathcal B(A)$ in this case as well.
	Finally, $\Fc$ and $S(\Fc)$ agree on the $k$-spaces contained in $H$,
	and $F\cap W=F\cap W'$ for every such $F$.
	Thus $\Fc=\mathcal H(W',t+(r-1)c)$.
\end{proof}

\section{The Erd\H{o}s--Ko--Rado and Katona theorems}\label{sec:critical}
In this section, we adopt the notation in Section \ref{sec:covers} and prove two classical intersection theorems for vector spaces. To prove Theorem~\ref{thm:main}, we first treat the case $n=2k$ in Section \ref{sec:point}, and then finish the proof in Section \ref{sec:reduction} by induction on $n$.
In Section~\ref{sec:katona} we prove Theorem~\ref{thm:katona}.

\subsection{The case $n=2k$}\label{sec:point}

We first consider the case $n=2k$ and $t=1$. For the upper bound, we use the spread argument of Greene and
Kleitman~\cite{GK}. When equality holds, we consider the spreads
through an arbitrary $k$-space $X\notin\Fc$ to determine how many
complements of $X$ belong to $\Fc$.

\begin{lemma}\label{lem:spread}
Let $n=2k$ and $\Fc\subseteq\qb Vk$ be intersecting. Then $|\Fc|\leq\qb{2k-1}{k-1}$. If equality holds, then each
$X\in\qb Vk\setminus\Fc$ has exactly $q^{k(k-1)}$ complements in $\Fc$.
\end{lemma}
\begin{proof}
A \emph{spread} is a family of $q^k+1$ members of $\qb Vk$ such that
each nonzero vector of $V$ lies in exactly one of them. Let
$K=\mathbb F_{q^k}$ and identify $V$ with $K^2$ as vector
spaces over $\mathbb F_q$. The $q^k+1$ one-dimensional $K$-subspaces
of $K^2$, viewed as $k$-spaces over $\mathbb F_q$, form a spread.

Since the general linear group acts transitively on $\qb Vk$,
every $k$-space lies in the same number of spreads. As $\Fc$ is
intersecting, we have $|\Fc\cap\mathcal S|\leq1$ for every spread
$\mathcal S$. Averaging over all spreads, we obtain $(q^k+1)|\Fc|/\qb{2k}k\leq1$, and so 
\[
 |\Fc|\leq\frac{1}{q^k+1}\qb{2k}k=\qb{2k-1}{k-1}.
\]

Suppose equality holds. Then $|\Fc\cap\mathcal S|=1$ for every
spread $\mathcal S$. Fix $X\in\qb Vk\setminus\Fc$. In any spread
through $X$, the other $q^k$ members are complements of $X$, and
exactly one of them belongs to $\Fc$. Any isomorphism between two
complements of $X$ extends to an automorphism of $V$ fixing $X$
pointwise. Hence every complement of $X$ lies in the same number
of spreads through $X$. Fix a complement $D$ of $X$. The correspondence
$L\mapsto\{v+L(v):v\in D\}$ is a bijection between the $q^{k^2}$
linear maps from $D$ to $X$ and the complements of $X$.
Let $m$ be the number of these complements in $\Fc$. Averaging
over all spreads through $X$, we obtain $q^k\cdot\frac{m}{q^{k^2}}=1$ and so $m=q^{k(k-1)}$.
\end{proof}

Suppose now that $\Fc$ is shifted and attains the bound in
Lemma~\ref{lem:spread}. We shall find $X\in\qb Vk\setminus\Fc$ and
an index $0\leq i\leq k-1$ such that all $q^{k(k-1)}$ complements
of $X$ in $\Fc$ lie in $\mathcal A_i^*(1)$. Counting all complements
of $X$ in $\mathcal A_i^*(1)$ will then show that $i=0$ or $i=k-1$.

\begin{lemma}\label{lem:point-equality}
Let $n=2k$ and let $\Fc\subseteq\qb Vk$ be a shifted intersecting family.
If $|\Fc|=\qb{2k-1}{k-1}$, then $\Fc=\mathcal A_0(1)$ or $\mathcal A_{k-1}(1)$.
\end{lemma}
\begin{proof}
Choose $F\in\Fc$ minimizing $\sum_{s=1}^{2k}\dim(F\cap E_s)$.
Let $X$ be the span of those $e_j$ for which $F\cap E_j=F\cap E_{j-1}$.
Then $X$ is a complement of $F$ satisfying $E_s=(F\cap E_s)\oplus(X\cap E_s)$ for all $s\in[2k]$. Indeed, the decomposition holds for $s=0$. At each step, one summand
remains unchanged and the other is enlarged by adjoining a vector
outside $E_{s-1}$.

Since $\Fc$ is intersecting and $F\cap X=\{0\}$, we have $X\notin\Fc$.
By Lemma~\ref{lemmacover}, we may fix an index $0\leq i\leq k-1$ such that
$\dim(F\cap E_{2i+1})=i+1$. It follows from the preceding
decomposition that $\dim(X\cap E_{2i+1})=i$.
For any complement $G$ of $X$ in $\Fc$, we have
\[
 \dim(G\cap E_s)\leq s-\dim(X\cap E_s)=\dim(F\cap E_s)
 \;\;\;\;\mbox{for all}\;s\in[2k].
\]
By the minimality of the sum, equality holds for every $s$.
In particular, $\dim(G\cap E_{2i+1})=i+1$ and so $G\in\mathcal A_i^*(1)$.

Put $U=F\cap E_{2i+1}$ and $W=X\cap E_{2i+1}$.
Every complement of $X$ can be uniquely written as $G_L=\{v+L(v):v\in F\}$, where $L:F\to X$ is a linear map. Since $E_{2i+1}=U\oplus W$, we have
\[
 G_L\cap E_{2i+1}=\{u+L(u):u\in U,\ L(u)\in W\}.
\]
As $\dim U=i+1$, it follows that $G_L\in\mathcal A_i^*(1)$
if and only if $L(U)\leq W$.
Each of the $q^{i(i+1)}$ linear maps from $U$ to $W$ extends in
$q^{k(k-i-1)}$ ways to a linear map from $F$ to $X$.

By Lemma~\ref{lem:spread}, $\Fc$ contains exactly $q^{k(k-1)}$
complements of $X$. Since all of them lie in $\mathcal A_i^*(1)$,
\[
 q^{k(k-1)}\leq q^{i(i+1)+k(k-i-1)}
 =q^{k(k-1)-i(k-1-i)}\leq q^{k(k-1)}.
\]
Thus $i(k-1-i)=0$ and so $i=0$ or $i=k-1$.
Equality in the first inequality shows that every complement of $X$
in $\mathcal A_i^*(1)$ belongs to $\Fc$.

If $i=0$, then $X\cap E_1=\{0\}$ and all complements of $X$
containing $E_1$ belong to $\Fc$. Suppose that $G\cap E_1=\{0\}$
for some $G\in\Fc$. The images of $X$ and $G$ in $V/E_1$ both
have dimension $k$ and hence have a common complement $Y/E_1$ by
Lemma~\ref{lem:complement}. Since $E_1\leq Y$, we have $X+Y=G+Y=V$.
Both sums are direct, as $\dim Y=k$.
Thus $Y$ is a complement of $X$ containing $E_1$ and so belongs to
$\Fc$. But $Y\cap G=\{0\}$, a contradiction.

If $i=k-1$, then $\dim(X\cap E_{2k-1})=k-1$ and all complements
of $X$ contained in $E_{2k-1}$ belong to $\Fc$.
Suppose that $G\nsubseteq E_{2k-1}$ for some $G\in\Fc$.
Since $E_{2k-1}$ is a hyperplane of $V$, we also have
$\dim(G\cap E_{2k-1})=k-1$.
By Lemma~\ref{lem:complement}, $X\cap E_{2k-1}$ and $G\cap E_{2k-1}$
have a common complement $Y$ in $E_{2k-1}$. Then $\dim Y=k$.
Since $Y\leq E_{2k-1}$, we have $Y\cap X=Y\cap G=\{0\}$.
Thus $Y$ is a complement of $X$ contained in $E_{2k-1}$ and so
belongs to $\Fc$, a contradiction.

In either case, $\Fc\subseteq\mathcal A_i(1)$. 
Since $|\mathcal A_i(1)|=\qb{2k-1}{k-1}=|\Fc|$, we have
$\Fc=\mathcal A_i(1)$.
\end{proof}

Next, we suppose $n=2k$ and $t\geq2$. By \eqref{eq:cover}, we see that every shifted
$t$-intersecting family $\Fc\subseteq\qb Vk$ satisfies $\Fc\subseteq\bigcup_{i=0}^{k-t}\mathcal A_i(t)$. If some $\mathcal A_i(t)$ contains $\Fc$, it suffices to show
that the intermediate families $\mathcal A_i(t)$, $0<i<k-t$,
are strictly smaller. Otherwise, we shall show that
$|\Fc\setminus\mathcal A_p(t)|<|\mathcal A_p(t)\setminus\Fc|$ for some $p\in\{0,k-t\}$.

We shall use the
following standard counting formula.

\begin{lemma}[{\cite[Lemma~9.3.2\,(iii)]{BCN}}]\label{lem:trace}
Let $n\geq k$, $\min\{k,s\}\geq a\geq0$ and $W\in\qb Vs$.
The number of $k$-spaces $F\leq V$ with $\dim(F\cap W)=a$ is
\[
 q^{(s-a)(k-a)}\qb sa\qb{n-s}{k-a}.
\]
\end{lemma}

Given a single member of $\Fc\setminus\mathcal A_i(t)$, we can exhibit
a subfamily of $\mathcal A_i(t)\setminus\Fc$ and determine its size.
We prove the following lower bound for $r\geq2$ without assuming $n=2k$, which is also needed in Section~\ref{sec:wise}.

\begin{lemma}\label{lem:loss}
Let $r\geq2$, $n\geq k\geq t$ and $(r-1)n>rk-t$.
Put $j=\lfloor(k-t)/(r-1)\rfloor$.
Let $\Fc\subseteq\qb Vk$ be shifted and $r$-wise $t$-intersecting.
Fix $i\in[0,j]$ and put $u=t+(r-1)i$.
If $\Fc\nsubseteq\mathcal A_i(t)$, then
\[
 |\mathcal A_i(t)\setminus\Fc|
 \geq q^{i(u-t+1)+(j+1)(k-u)}
       \qb{t+i-1}i\qb{n-u-j-1}{k-u}.
\]
\end{lemma}
\begin{proof}
Fix $G\in\Fc\setminus\mathcal A_i(t)$. Since $u+i=t+ri$, we have
$\dim(G\cap E_{u+i})\leq u-1$.
Let $F\in\Fc$ be arbitrary. By Lemma~\ref{lem:flag} applied to $G$ and
$r-1$ copies of $F$, there is an $s\in[t,n]$ such that $\dim(G\cap E_s)=t+(r-1)h$, where $h=s-\dim(F\cap E_s)$. Since $\dim(G\cap E_s)\leq\min\{k,s\}$, we have $h\leq j$
and $s\geq t+(r-1)h\geq t+h$.

If $h<i$, then $E_{t+h}\leq E_{t+i-1}$. Since $E_{t+h}\leq E_s$ and
$F\cap E_s$ has codimension $h$ in $E_s$, 
\[
 \dim(F\cap E_{t+i-1})\geq\dim(F\cap E_{t+h})\geq(t+h)-h=t.
\]
If $h\geq i$, then
\[
 \dim(G\cap E_s)-\dim(G\cap E_{u+i})
 \geq t+(r-1)h-(u-1)
 =(r-1)(h-i)+1\geq h-i+1.
\]
At each step of the flag, the dimension of the intersection with $G$
increases by at most one. Hence $s-(u+i)\geq h-i+1$ and so $s\geq u+h+1$.
Since $h\leq j<n-k$ and $u\leq k$, we also have
$u+h+1\leq u+j+1\leq n$.
The same codimension argument yields
\[
 \dim(F\cap E_{u+j+1})\geq\dim(F\cap E_{u+h+1})\geq(u+h+1)-h=u+1.
\]
Consequently, no $F\in\Fc$ satisfies both
\begin{equation}\label{eq:excluded}
 \dim(F\cap E_{t+i-1})\leq t-1
 \quad\text{and}\quad
 \dim(F\cap E_{u+j+1})\leq u.
\end{equation}

To construct members of $\mathcal A_i(t)\setminus\Fc$, choose a $u$-space
$U\leq E_{u+i}$ with $\dim(U\cap E_{t+i-1})=t-1$.
Let $F$ be any $k$-space with $F\cap E_{u+j+1}=U$.
Since $E_{t+i-1}\leq E_{u+i}\leq E_{u+j+1}$, we have
\[
 F\cap E_{u+i}=U
 \quad\text{and}\quad
 \dim(F\cap E_{t+i-1})=\dim(U\cap E_{t+i-1})=t-1.
\]
Thus $F\in\mathcal A_i^*(t)$. Moreover, $F$ satisfies \eqref{eq:excluded}
and so $F\notin\Fc$.

By Lemma~\ref{lem:trace}, there are $q^{i(u-t+1)}\qb{t+i-1}i$ choices for $U$.
For each such $U$, choosing $F$ amounts to choosing a $(k-u)$-space
in $V/U$ disjoint from $E_{u+j+1}/U$. Applying Lemma~\ref{lem:trace}
in $V/U$, we obtain $q^{(j+1)(k-u)}\qb{n-u-j-1}{k-u}$ choices for $F$.
Since $F$ uniquely determines $U=F\cap E_{u+j+1}$, we obtain the desired lower bound by multiplying the two counts.
\end{proof}

We return to $r=2$ and $n=2k$. The next lemma provides the strict inequalities
needed to show that the two endpoint families are the only shifted
$t$-intersecting families of maximum size.

\begin{lemma}\label{lem:pair-sums}
Let $n=2k$ and $k>t\geq2$, and put $j=k-t$.
\begin{itemize}
\item[\rm(i)] For each $i$ with $0<i<j$, we have $|\mathcal A_i(t)|<|\mathcal A_0(t)|=|\mathcal A_j(t)|$.
\item[\rm(ii)] Let $\Fc\subseteq\qb Vk$ be a shifted $t$-intersecting family
such that $\Fc\nsubseteq\mathcal A_i(t)$ for every $i\in[0,j]$.
Then for each $p\in\{0,j\}$ we have $|\mathcal A_0(t+1)|+\sum_{i=1}^{j-1}|\Fc\cap\mathcal A_i(t)|
<|\mathcal A_p(t)\setminus\Fc|.$
\end{itemize}
\end{lemma}

We postpone the proof of Lemma~\ref{lem:pair-sums} to Section~\ref{sec:pair-estimates}.
With these estimates, we can now establish Theorem~\ref{thm:main}
for shifted families when $n=2k$ and $t\geq2$.

\begin{lemma}\label{lem:critical-cover}
Let $n=2k$ and $k>t\geq2$, and let $\Fc\subseteq\qb Vk$ be shifted and 
$t$-intersecting. Then $|\Fc|\leq\qb{2k-t}{k-t}$.
Equality holds if and only if $\Fc=\mathcal A_0(t)$ or $\mathcal A_{k-t}(t)$.
\end{lemma}
\begin{proof}
Put $j=k-t$. Suppose first that $\Fc\subseteq\mathcal A_i(t)$ for some
$0\leq i\leq j$. By Lemma~\ref{lem:pair-sums}\,\textup{(i)} and the sizes of
the two endpoint families, $|\Fc|\leq|\mathcal A_i(t)|\leq\qb{2k-t}{k-t}$, with equality throughout if and only if $\Fc=\mathcal A_i(t)$ and
$i\in\{0,j\}$. We may therefore assume that
$\Fc\nsubseteq\mathcal A_i(t)$ for every $0\leq i\leq j$.

Put
\[
 \Fc'=\Fc\setminus\left(\mathcal A_0(t+1)\cup
                         \bigcup_{i=1}^{j-1}\mathcal A_i(t)\right).
\]
We show that one of the two endpoint families contains $\Fc'$.
Since $\mathcal A_i(t+1)\subseteq\mathcal A_i(t)$ for $1\leq i<j$
and $\mathcal A_j(t+1)=\emptyset$, we have
$\Fc'\cap\mathcal A_i(t+1)=\emptyset$ for every $0\leq i\leq j$.
If $\Fc'\nsubseteq\mathcal A_0(t)$, fix $F\in\Fc'\setminus\mathcal A_0(t)$.
Then $F\notin\mathcal A_i(t)$ for every $0\leq i<j$.
By Lemma~\ref{lem:common}, for each $G\in\Fc'$
there is an $i\in[0,j]$ such that $F,G\in\mathcal A_i^*(t)$.
Hence $i=j$ and so $\Fc'\subseteq\mathcal A_j(t)$.

Choose $p\in\{0,j\}$ such that $\Fc'\subseteq\mathcal A_p(t)$.
Then
\[
 |\Fc\setminus\mathcal A_p(t)|
 \leq|\Fc\setminus\Fc'|
 \leq|\mathcal A_0(t+1)|+\sum_{i=1}^{j-1}|\Fc\cap\mathcal A_i(t)|
 <|\mathcal A_p(t)\setminus\Fc|,
\]
where the strict inequality follows from Lemma~\ref{lem:pair-sums}\,\textup{(ii)}.
Hence $|\Fc|<|\mathcal A_p(t)|$, as required.
\end{proof}

\subsection{Proof of Theorem~\ref{thm:main}}\label{sec:reduction}
Let $\Fc\subseteq\qb Vk$ be $t$-intersecting. Fix an ordered basis $e_1,e_2,\ldots,e_n$ of $V$, and set $E_0=\{0\}$ and $E_i=\Span{e_1,\ldots,e_i}$ for $i=1,2,\ldots,n$. By
Corollary~\ref{cor:iteration} with $r=2$, a sequence of shifts takes
$\Fc$ to a shifted $t$-intersecting family $\mathcal G\subseteq\qb Vk$ with $|\mathcal G|=|\Fc|$.
We proceed by induction on $n$, simultaneously for all $k$ and $t$
with $n\geq2k$ and $k\geq t$, and show that every shifted $t$-intersecting family $\mathcal G\subseteq\qb Vk$
satisfies $|\mathcal G|\leq\qb{n-t}{k-t}$, with equality only if $\mathcal G=\mathcal A_0(t)$ or, when $n=2k$,
$\mathcal G=\mathcal A_{k-t}(t)$.

If $k=t$, then $\mathcal G\subseteq\mathcal A_0(t)=\{E_t\}$
by \eqref{eq:cover} with $j=0$.
This settles the base case $n=2$, where $k=t=1$.
We may therefore assume that $k>t$.

Suppose first that $n=2k$. For $t=1$, the bound follows from
Lemma~\ref{lem:spread} and the equality statement from
Lemma~\ref{lem:point-equality}. For $t\geq2$, both follow from
Lemma~\ref{lem:critical-cover}.

Suppose now that $n>2k$ and put $H=E_{n-1}$.
Since $E_{2k-t}\leq H$, it follows from Corollary~\ref{cor:uniform} with $r=2$ that $\dim(F\cap G\cap H)\geq\dim(F\cap G\cap E_{2k-t})\geq t$ for all $F,G\in\mathcal G$.
Thus the family 
$\mathcal G_0\cup\mathcal G_1=\{F\cap H:F\in\mathcal G\}$ is $t$-intersecting, where
\[
 \mathcal G_0=\{F\in\mathcal G:F\leq H\}
 \quad\text{and}\quad
 \mathcal G_1=\{F\cap H:F\in\mathcal G,\ F\nsubseteq H\}.
\]

We observe that both $\mathcal G_0$ and $\mathcal G_1$ are shifted with respect to
$e_1,\ldots,e_{n-1}$. Indeed, fix $i\in\{0,1\}$ and let $J$ be a hyperplane of $H$.
For $A\in\mathcal G_i$ with $A\nsubseteq J$, choose $F\in\mathcal G$
such that $F\cap H=A$. Put $\widehat J=J\oplus\Span{e_n}$.
Since $\widehat J\cap H=J$, we have $F\nsubseteq\widehat J$
and $\alpha_{\widehat J}=\alpha_J$. By Lemma~\ref{lem:fixed}\,\textup{(iii)},
$F'=(F\cap\widehat J)+\Span{\alpha_J}\in\mathcal G$.
As $\alpha_J\in H$, we have
\[
 F'\cap H=(F\cap\widehat J\cap H)+\Span{\alpha_J}
 =(A\cap J)+\Span{\alpha_J}.
\]
Since $\dim(F'\cap H)=\dim A=k-i$, we have
$F'\cap H\in\mathcal G_i$. Thus $\mathcal G_i$ satisfies condition~\textup{(iii)} of Lemma~\ref{lem:fixed} in $H$, and hence is shifted.

By the bijection following \eqref{equdeffibre}, we have
$|\mathcal B(A)|=|H/A|=q^{n-k}$ for each $A\in\mathcal G_1$. Since $n-1\geq2k$ and $k-1\geq t$, the induction hypothesis applies
to both $\mathcal G_0$ and $\mathcal G_1$. Counting the members $F$ of $\mathcal G$ according to
$F\cap H$, we obtain
\[
 \begin{aligned}
 |\mathcal G|=|\mathcal G_0|+\sum_{A\in\mathcal G_1}|\mathcal G\cap\mathcal B(A)|
 \leq|\mathcal G_0|+q^{n-k}|\mathcal G_1|
 \leq\qb{(n-1)-t}{k-t}+q^{n-k}\qb{(n-1)-t}{(k-1)-t}=\qb{n-t}{k-t}.
 \end{aligned}
\]

Suppose $|\mathcal G|=\qb{n-t}{k-t}$. Then both $\mathcal G_0$ and $\mathcal G_1$ attain their
respective bounds. Since $n-1>2(k-1)$, the induction hypothesis yields
\[
 \mathcal G_1=\left\{A\in\qb H{k-1}:E_t\leq A\right\}.
\]
By induction, either $\mathcal G_0$ is the full $t$-star
in $\qb Hk$ with centre $E_t$, or $n=2k+1$ and $\mathcal G_0=\qb{E_{2k-t}}k$.
The latter case is impossible. Indeed, $\mathcal G_0$ would then contain
$F_0=\Span{e_{k-t+1},\ldots,e_{2k-t}}$.
But $E_{k-1}\in\mathcal G_1$ and $\dim(F_0\cap E_{k-1})=t-1$,
contrary to the fact that $\mathcal G_0\cup\mathcal G_1$ is $t$-intersecting.
Thus $E_t\leq F\cap H$ for every $F\in\mathcal G$ and so
$\mathcal G\subseteq\mathcal A_0(t)$, with equality since both families
have size $\qb{n-t}{k-t}$.
This completes the induction.

Thus $|\Fc|=|\mathcal G|\leq\qb{n-t}{k-t}$. If equality holds, then $\mathcal G=\mathcal A_c(t)=\mathcal H(E_{t+2c},t+c)$, where $c=0$ or, when $n=2k$, $c=k-t$. Since $n>2k-t$ and $k\geq t+c$, we may apply
Lemma~\ref{lem:inverse} with $r=2$ to reverse the shifts one at a time.
It follows that $\Fc=\mathcal H(W,t+c)$ for some $W\in\qb V{t+2c}$,
as required. \qed

\subsection{Katona's nonuniform intersection theorem}\label{sec:katona}

Following Frankl and Tokushige~\cite{FT}, we pair the dimensions $k$ and
$\ell=n+t-1-k$ for $t\leq k<\lfloor(n+t)/2\rfloor$.
In proving Theorem~\ref{thm:katona}, we shift the family $\Fc$ as a whole,
preserving the number of members of each dimension.
If the shifted family contains a $k$-space, it must omit all complements
of $E_{k-t+1}$, each of which has dimension $\ell$.
We shall use Theorem~\ref{thm:main} in $V$ or its dual $V^*$ to show
that these complements outnumber the $k$-spaces in the family.

For $F\leq V$, write $F^\circ$ for its annihilator in $V^*$. Then
$\dim F^\circ=n-\dim F$. For $F,G\leq V$, we have
$F^\circ\cap G^\circ=(F+G)^\circ$ and so $\dim(F^\circ\cap G^\circ)=n-\dim(F+G)$.

\begin{proof}[Proof of Theorem~\ref{thm:katona}]
Put $d=\lfloor(n+t)/2\rfloor$. By Corollary~\ref{cor:iteration} with $r=2$, a sequence of shifts takes
$\Fc$ to a shifted $t$-intersecting family $\mathcal G$.
Writing $\Fc_k=\Fc\cap\qb Vk$ and $\mathcal G_k=\mathcal G\cap\qb Vk$,
we have $|\mathcal G_k|=|\Fc_k|$ for all $0\leq k\leq n$.
Also, $\Fc_k=\emptyset$ for $k<t$.

Fix $k$ with $t\leq k<d$ and put $\ell=n+t-1-k>k$. We claim that 
\begin{equation}\label{eq:katona-pair}
 |\Fc_k|+|\Fc_\ell|\leq\qb n\ell
\end{equation}
with equality if and only if $\Fc_k=\emptyset$ and $\Fc_\ell=\qb V\ell$.
The claim is immediate if $\Fc_k=\emptyset$. We shall show
that \eqref{eq:katona-pair} is strict whenever
$\Fc_k\ne\emptyset$. Fix
$F\in\mathcal G_k$, and put $b=n-\ell=k-t+1$.
Suppose that some $G\in\mathcal G_\ell$ is a complement of $E_b$.
By Lemma~\ref{lem:flag}, there is an $s\in[t,n]$ such that $\dim(F\cap E_s)+\dim(G\cap E_s)=s+t$. Since $\dim(G\cap E_s)\geq t$ and $G\cap E_b=\{0\}$, we have $s>b$.
Thus $E_s=E_b\oplus(G\cap E_s)$ and so $\dim(F\cap E_s)=s+t-(s-b)=b+t=k+1$, 
a contradiction.
Thus no complement of $E_b$ belongs to $\mathcal G_\ell$. By Lemma~\ref{lem:trace}
with $a=0$, there are $q^{b\ell}$ such complements. Hence $
 |\Fc_\ell|=|\mathcal G_\ell|\leq\qb n\ell-q^{\ell(n-\ell)}.$

It remains to show that
$|\Fc_k|<q^{\ell(n-\ell)}$. If $n\geq2k$, then $|\Fc_k|\leq\qb{n-t}{k-t}$
by Theorem~\ref{thm:main}.
If $n<2k$, then $\dim(F+G)\leq2k-t$ for all $F,G\in\Fc_k$ and so
$\{F^\circ:F\in\Fc_k\}$ is an $(n-2k+t)$-intersecting family of
$(n-k)$-spaces in $V^*$. Since $n>2(n-k)$ and $n-2k+t=\ell-k+1\geq2$,
we have $|\Fc_k|\leq\qb{2k-t}{k-t}$ by Theorem~\ref{thm:main}.
Now $\max\{n-t,2k-t\}\leq n-1$ and $k-t=n-1-\ell$. Thus in either case
\[
 |\Fc_k|\leq\qb{n-1}{k-t}=\qb{n-1}\ell
 =\prod_{h=1}^{\ell}\frac{q^{b+h-1}-1}{q^h-1}
 <\prod_{h=1}^{\ell}\frac{q^{b+h-1}}{q^{h-1}}
 =q^{b\ell}=q^{\ell(n-\ell)},
\]
where we used $b=n-\ell$ and $q^h-1\geq q^{h-1}$ for $h\geq1$.
This proves the claim.

\textup{(i)}\; If $n+t=2d$, the map
$k\mapsto2d-1-k$ pairs the dimensions $t\leq k<d$ with the dimensions $d\leq\ell<n$.
Summing \eqref{eq:katona-pair} and using $|\Fc_n|\leq1$
gives the bound in \textup{(i)}. If equality holds, then $V\in\Fc$ and
\eqref{eq:katona-pair} is tight for each pair $(k,\ell)$, so
$\Fc_k=\emptyset$ and $\Fc_\ell=\qb V\ell$.

\textup{(ii)}\; If $n+t=2d+1$, the map $k\mapsto2d-k$ pairs the dimensions
$t\leq k<d$ with the dimensions $d<\ell<n$.
As in \textup{(i)}, $|\Fc|-|\Fc_d|\leq\sum_{k=d+1}^n\qb nk$,
with equality only if $\Fc_k=\emptyset$ for $k<d$ and $\Fc_k=\qb Vk$ for $k>d$.
Since $\dim(F+G)\leq2d-t=n-1$ for all $F,G\in\Fc_d$,
$\{F^\circ:F\in\Fc_d\}$ is an intersecting family of $(n-d)$-spaces in $V^*$.
As $n-2(n-d)=t-1\geq0$, by Theorem~\ref{thm:main}
\[
 |\Fc_d|\leq\qb{n-1}{n-d-1}=\qb{n-1}d.
\]
Equality in \textup{(ii)} requires both bounds to be tight.
By duality, a full $1$-star in $V^*$ corresponds to all $d$-spaces in a fixed
hyperplane of $V$. The other equality case in Theorem~\ref{thm:main} requires
$n=2(n-d)$, or equivalently $t=1$, and yields all $d$-spaces containing
a fixed $1$-space.
\end{proof}

\section{The complete \texorpdfstring{$r$-wise $t$}{r-wise t}-intersection theorem}\label{sec:wise}
In this section we prove Theorem \ref{thm:wise}. For $r=2$, both endpoint families attain the bound in Theorem~\ref{thm:main}
when $n=2k$ and $k>t$.
We now assume that $r\geq3$, $n\geq k\geq t$ and $(r-1)n>rk-t$.
Write $k-t=(r-1)j+\ell$ with $0\leq\ell\leq r-2$.
Let $\Fc\subseteq\qb Vk$ be a shifted $r$-wise $t$-intersecting family.
By \eqref{eq:cover}, we have $\Fc\subseteq\bigcup_{i=0}^j\mathcal A_i(t)$. If $j=0$, then $\Fc\subseteq\mathcal A_0(t)$. Assume now that $j\geq1$.
Unless otherwise indicated, sums and unions over $i$ in this section range from $0$ to $j$.
We shall show that the maximum is attained by a unique shifted family,
either $\mathcal A_0(t)$ or $\mathcal A_j(t)$.

\begin{lemma}\label{lem:family-bounds}
Let $r\geq3$, $n\geq k\geq t$ and $(r-1)n>rk-t$.
Put $j=\lfloor(k-t)/(r-1)\rfloor$ and assume $j\geq1$.
Let $\Fc\subseteq\qb Vk$ be a shifted $r$-wise $t$-intersecting family and put $\mathcal R=\Fc\setminus\bigcup_{i=0}^j\mathcal A_i(t+1)$.
\begin{itemize}
\item[\rm(i)] Let $p\in\{0,j\}$. If $\mathcal R\subseteq\mathcal A_p(t)$, then
\begin{equation}\label{eq:cover-inside}
 |\Fc|\leq|\mathcal A_p(t)|-|\mathcal A_p(t)\setminus\Fc|+\sum_{i\ne p}|\mathcal A_i(t+1)|.
\end{equation}
\item[\rm(ii)] Let $\varnothing\ne I\subseteq\{0,j\}$.
If $\mathcal R\nsubseteq\mathcal A_p(t)$ for every $p\in I$, then 
\begin{equation}\label{eq:cover-outside}
 |\Fc|\leq\sum_{p\in I}|\mathcal A_p(t+1)|+\sum_{i\notin I}|\mathcal A_i(t)|.
\end{equation}
\end{itemize}
\end{lemma}

\begin{proof}
\textup{(i)}\quad Since $\mathcal R\subseteq\mathcal A_p(t)$ and
$\mathcal A_p(t+1)\subseteq\mathcal A_p(t)$, we have $\Fc\setminus\mathcal A_p(t)\subseteq\bigcup_{i\ne p}\mathcal A_i(t+1)$. Combining this inclusion with $|\Fc\cap\mathcal A_p(t)|=|\mathcal A_p(t)|-|\mathcal A_p(t)\setminus\Fc|$
proves \eqref{eq:cover-inside}.

\textup{(ii)}\quad For each $p\in I$, fix $G_p\in\mathcal R\setminus\mathcal A_p(t)$.
Let $F\in\mathcal R$. Since $r\geq3$ and $|I|\leq2$, we have $r-|I|\geq1$.
Apply Lemma~\ref{lem:common} to the $r$-tuple in $\Fc$ consisting of the $G_p$
for $p\in I$ and $r-|I|$ copies of $F$.
There is an $i$ such that $F$ and all the $G_p$ belong to $\mathcal A_i^*(t)$.
For each $p\in I$, the choice of $G_p$ rules out $i=p$.
Thus $\mathcal R\subseteq\bigcup_{i\notin I}\mathcal A_i(t)$. By the definition of $\mathcal R$ and the inclusions
$\mathcal A_i(t+1)\subseteq\mathcal A_i(t)$, we have $\Fc\subseteq\bigcup_{p\in I}\mathcal A_p(t+1)\,\cup\,
              \bigcup_{i\notin I}\mathcal A_i(t)$, which proves \eqref{eq:cover-outside}.
\end{proof}

For $0\leq p\leq j$, put $\mathcal D_p=\mathcal A_p(t)\setminus\mathcal A_p(t+1)$.
Thus the term $|\mathcal A_p(t+1)|$ in \eqref{eq:cover-outside} equals
$|\mathcal A_p(t)|-|\mathcal D_p|$.
To bound $|\mathcal A_p(t)\setminus\Fc|$ from below in \eqref{eq:cover-inside},
we use the following weights.
For $0\leq i\leq j$, let $u=t+(r-1)i$ and put
\begin{equation}\label{eq:scale}
 w_i=q^{iu+(n-k)(k-u)}
    =q^{k(n-k)-(n-k-i)(t+(r-1)i)}.
\end{equation}
Substituting $k-t=(r-1)j+\ell$ into \eqref{eq:scale} gives
\begin{equation}\label{eq:ratios}
w_j/w_0=q^{j(rk-(r-1)n-\ell)}
 \quad\text{and}\quad
 w_i=w_0^{1-i/j}w_j^{i/j}q^{-(r-1)i(j-i)}
 \;\text{for all }0\leq i\leq j.
\end{equation}

The next lemma bounds the sums in Lemma~\ref{lem:family-bounds}.
When $w_0=w_j$, we also need to compare the two endpoint families.
We prove Lemmas~\ref{lem:sums} and~\ref{lem:endpoints} in
Sections~\ref{sec:cover-estimates} and~\ref{sec:end-estimates}, respectively.

\begin{lemma}\label{lem:sums}
Let $r\geq3$, $n\geq k\geq t$ and $(r-1)n>rk-t$. Suppose $j:=\lfloor(k-t)/(r-1)\rfloor\geq1$.
\begin{itemize}
\item[\rm(i)] If $w_0\ne w_j$ and $p\in\{0,j\}$ satisfies $w_p=\max\{w_0,w_j\}$, then $\sum_{i\ne p}|\mathcal A_i(t+1)|<w_p$ and $\sum_{i\ne p}|\mathcal A_i(t)|<|\mathcal D_p|$.
\item[\rm(ii)] If $w_0=w_j$, then $\sum_{i=0}^{j-1}|\mathcal A_i(t+1)|<w_j$ and $|\mathcal A_0(t+1)|+\sum_{i=1}^{j-1}|\mathcal A_i(t)|<|\mathcal D_j|$.
\end{itemize}
\end{lemma}

\begin{lemma}\label{lem:endpoints}
Let $r\geq3$, $n\geq k\geq t$ and $(r-1)n>rk-t$.
Write $k-t=(r-1)j+\ell$ with $0\leq\ell\leq r-2$.
Suppose that $j\geq1$ and $w_0=w_j$.
\begin{itemize}
\item[\rm(i)] If $\ell=0$, then $|\mathcal A_0(t)|>|\mathcal A_j(t)|$.
\item[\rm(ii)] If $\ell>0$, then $|\mathcal A_j(t)|>|\mathcal A_0(t)|$
and $|\mathcal D_j|>|\mathcal D_0|$.
\end{itemize}
\end{lemma}

\begin{proof}[Proof of Theorem~\ref{thm:wise}]
Let $\Fc\subseteq\qb Vk$ be an $r$-wise $t$-intersecting family
of maximum size.
By Corollary~\ref{cor:iteration}, a sequence of shifts takes $\Fc$ to a shifted
$r$-wise $t$-intersecting family $\mathcal G\subseteq\qb Vk$ with $|\mathcal G|=|\Fc|$.
Thus $\mathcal G$ also has maximum size.
If $j=0$, then $\mathcal G\subseteq\mathcal A_0(t)$ by \eqref{eq:cover}.
Since $\mathcal A_0(t)$ is a full $t$-star, we have
$\mathcal G=\mathcal A_0(t)=\mathcal A_j(t)$.

Suppose now that $j\geq1$ and put $\mathcal R=\mathcal G\setminus\bigcup_{i=0}^j\mathcal A_i(t+1)$.
Since both endpoint families are $r$-wise $t$-intersecting, we have $|\mathcal G|\geq\max\{|\mathcal A_0(t)|,|\mathcal A_j(t)|\}$. Let $I=\{p\in\{0,j\}:w_p=\max\{w_0,w_j\}\}$. We first show that $\mathcal R\subseteq\mathcal A_p(t)$ for some $p\in I$.

Suppose, to the contrary, that $\mathcal R\nsubseteq\mathcal A_p(t)$ for every $p\in I$.
If $I=\{p\}$, then $w_0\ne w_j$. It follows from \eqref{eq:cover-outside}
and Lemma~\ref{lem:sums}\,\textup{(i)} that 
\[
 |\mathcal G|\leq|\mathcal A_p(t+1)|+\sum_{i\ne p}|\mathcal A_i(t)|
 <|\mathcal A_p(t+1)|+|\mathcal D_p|=|\mathcal A_p(t)|,
\]
a contradiction.
If $I=\{0,j\}$, then $w_0=w_j$. It follows from \eqref{eq:cover-outside}
and Lemma~\ref{lem:sums}\,\textup{(ii)} that
\[
 |\mathcal G|\leq|\mathcal A_0(t+1)|+\sum_{i=1}^{j-1}|\mathcal A_i(t)|+|\mathcal A_j(t+1)|
 <|\mathcal D_j|+|\mathcal A_j(t+1)|=|\mathcal A_j(t)|,
\]
again a contradiction.

Fix $p\in I$ with $\mathcal R\subseteq\mathcal A_p(t)$.
We claim that $\mathcal G\subseteq\mathcal A_p(t)$.
Suppose otherwise and put $u=t+(r-1)p$.
Applying $\qb ab\geq q^{b(a-b)}$ for $a\geq b\geq0$ to the two Gaussian
coefficients in Lemma~\ref{lem:loss} with $i=p$, we obtain
$|\mathcal A_p(t)\setminus\mathcal G|\geq q^{pu+(n-k)(k-u)}=w_p$.
Thus, by \eqref{eq:cover-inside},
\[
 |\mathcal A_p(t)|\leq|\mathcal G|\leq
 |\mathcal A_p(t)|-w_p+\sum_{i\ne p}|\mathcal A_i(t+1)|.
\]
It follows that $\sum_{i\ne p}|\mathcal A_i(t+1)|\geq w_p$.
Since $p\in I$, we must have $w_0=w_j$ by Lemma~\ref{lem:sums}\,\textup{(i)}.

Substituting $w_p=w_j$ and
$|\mathcal A_p(t)|=|\mathcal D_p|+|\mathcal A_p(t+1)|$
into the upper bound on $|\mathcal G|$, we obtain
\[
 |\mathcal D_p|\leq|\mathcal G|
 \leq|\mathcal D_p|-w_j+\sum_{i=0}^j|\mathcal A_i(t+1)|
 <|\mathcal D_p|+|\mathcal A_j(t+1)|,
\]
where the strict inequality follows from Lemma~\ref{lem:sums}\,\textup{(ii)}.
Hence $\mathcal A_j(t+1)\ne\emptyset$, which implies
$t+1+(r-1)j=k-\ell+1\leq k$ and so $\ell>0$.
By Lemma~\ref{lem:endpoints}\,\textup{(ii)}, we have $|\mathcal D_p|\leq|\mathcal D_j|$.
Thus $|\mathcal G|<|\mathcal D_j|+|\mathcal A_j(t+1)|=|\mathcal A_j(t)|$,
a contradiction.

It follows that $\mathcal G\subseteq\mathcal A_p(t)$ and so
$\mathcal G=\mathcal A_p(t)$.
If $w_0\ne w_j$, then $p$ is the index of the larger weight.
If $w_0=w_j$, then $\mathcal G$ must be the larger of the two endpoint families,
and so by Lemma~\ref{lem:endpoints} we have $p=0$ if $\ell=0$ and $p=j$ if $\ell>0$.
By \eqref{eq:ratios}, the condition for $p=0$ is
$rk-(r-1)n\leq0$ when $\ell=0$ and $rk-(r-1)n<\ell$ when $\ell>0$.
Since $rk-(r-1)n$ is an integer, we have $p=0$ if and only if
$rk-(r-1)n<\max\{1,\ell\}$.

Let $c=0$ in \textup{(i)} and $c=j$ in \textup{(ii)}.
In both cases, including $j=0$, we have $\mathcal G=\mathcal A_c(t)=\mathcal H(E_{t+rc},t+(r-1)c)$. Since $t+(r-1)c\leq k$, we may apply Lemma~\ref{lem:inverse}
to reverse the shifts one at a time.
It follows that $\Fc=\mathcal H(W,t+(r-1)c)$ for some $W\in\qb V{t+rc}$.
\end{proof}

\section{Shifting and graph homomorphisms}\label{sec:applications}

After outlining both graph applications (Section~\ref{sec:graph-outline}),
we establish a shifting result for alternating multilinear forms
(Section~\ref{sec:vanish}) and apply it to prove
Theorem~\ref{thm:hom} in Section~\ref{sec:hom} and
Theorem~\ref{thm:weighted} in Section~\ref{sec:weighted}.

Let $G$ be a simple graph on $[n]$ with $m$ edges.
We say that $G$ is \emph{shifted} if $E(G)$ is shifted as a
$2$-uniform family. For $1\leq i<j\leq n$, let $S_{ij}(G)$
be the graph on $[n]$ with edge set $S_{ij}(E(G))$.
Explicitly, we replace $ja$ by $ia$ for each
$a\in[n]\setminus\{i,j\}$ such that $ja\in E(G)$ and
$ia\notin E(G)$, leaving all other edges unchanged. Recall from Section~\ref{sec:shift} that a finite sequence of shifts transforms
$G$ into a shifted graph with the same number of edges.

\subsection{Outline of the proofs of Theorems \ref{thm:hom} and \ref{thm:weighted}}\label{sec:graph-outline}

We seek to maximize $\hom(G,O_{q,s})$ and $k_r(G)+\lambda k_r^-(G)$
over graphs on $[n]$ with $m$ edges. In both proofs we proceed
as follows.
\begin{itemize}
	\item[\rm(i)] Use shifting in vector spaces to show that neither
	quantity decreases under a graph shift.
	\item[\rm(ii)] Prove the desired bounds for shifted graphs.\vspace{0.5em}
\end{itemize}

In both applications, we represent the objects to be counted
by subspaces. Let $e_1,\ldots,e_n$ denote the standard basis
of $\mathbb F_q^n$ or $\mathbb F_2^n$, as appropriate.

For Theorem~\ref{thm:hom}, we represent each homomorphism
$f:G\to O_{q,s}$ by the $n$-subspace
\[
\Span{(e_a,f(a)):a\in[n]}\leq\mathbb F_q^n\oplus\mathbb F^{2s}.
\]
This is the graph of the linear map taking $e_a$ to $f(a)$
for all $a\in[n]$. Applying Proposition~\ref{prop:forms}\,\textup{(ii)}
to the bilinear form defining $O_{q,s}$ gives
$\hom(G,O_{q,s})\leq\hom(S_{ij}(G),O_{q,s})$
(Corollary~\ref{cor:homshift}).
When $G$ is shifted, we successively delete isolated or
universal vertices to express $\hom(G,O_{q,s})$ as a symmetric
convex function of the vector $z(G)$ defined in~\eqref{eq:hom-z}
(Lemma~\ref{lem:homcount}). Using the edge bounds in
Lemma~\ref{lem:diag}, we show that either $z(L_{n,m})$ or 
$z(C_{n,m})$ majorizes $z(G)$. The desired bound then follows
from Rado's theorem (Theorem~\ref{thm:rado}).

For Theorem~\ref{thm:weighted}, we represent a copy of $K_r^-$
formed by two adjacent $(r-1)$-cliques with vertex sets
$B\cup\{x\}$ and $B\cup\{y\}$ by the $(r-1)$-subspace
\[
\Span{e_a:a\in B}+\Span{e_x+e_y}\leq\mathbb F_2^n.
\]
Viewing this subspace as the kernel of a surjective linear map
$\mathbb F_2^n\to\mathbb F_2^{n-r+1}$, we apply
Proposition~\ref{prop:forms}\,\textup{(i)} to the determinant
(Corollary~\ref{cor:coordinate-shift}). Using
Lemma~\ref{lem:clique-shift} and a suitable choice of representatives,
we obtain an injection from the copies of $K_r^-$ in $G$ into
those in $S_{ij}(G)$. By counting the copies missed by the
injection and using \eqref{eq:copies}, we show that any loss
in $k_r^-$ is at most twice the gain in $k_r$
(Lemma~\ref{cor:adjacent}).
For shifted graphs, we establish the colex bound for $r=4$
by rearranging edges (Lemma~\ref{lem:four}). The case $r\geq5$
follows by induction on $n$ using the recurrence
\eqref{eq:weighted-deletion}.

\subsection{Alternating multilinear forms}\label{sec:vanish}

Both applications involve systems of equations indexed by a family
of sets and defined by an alternating multilinear form.
If we shift the indexing family, how can we map distinct solutions
of the original system to distinct solutions of the new one?

For instance, let $W=\mathbb F_q^{2s}$ and consider the problem
of counting homomorphisms from a graph $G$ on $[n]$ to
$O_{q,s}$. A bilinear form $\omega$ on $W$ is \emph{alternating}
if $\omega(x,x)=0$ for all $x\in W$, and is \emph{nondegenerate}
if for every nonzero $x\in W$ there exists $y\in W$ such
that $\omega(x,y)\ne0$. If $\omega$ satisfies both conditions, the pair $(W,\omega)$
is called a \emph{symplectic space}. Let $\omega$ be the nondegenerate alternating bilinear form fixed in Section~\ref{sec:graph-intro}.
By the definition of adjacency in $O_{q,s}$, a tuple
$(x_1,\ldots,x_n)\in W^n$ defines a homomorphism $a\mapsto x_a$
from $G$ to $O_{q,s}$ if and only if
\[
 \omega(x_a,x_b)=0\quad\text{for all }ab\in E(G).
\]
An $(i,j)$-shift of $G$ replaces the indexing family $E(G)$
by $S_{ij}(E(G))$. Thus, to prove that
$\hom(G,O_{q,s})\leq\hom(S_{ij}(G),O_{q,s})$, it suffices to construct
an injection from the original solution set into the new one.

We now replace $E(G)$ by a $d$-uniform family and the bilinear
form defining $O_{q,s}$ by an alternating $d$-linear form.
Let $n\geq d\geq1$ and let $W$ be a finite-dimensional vector space
over $\mathbb F_q$. An \emph{alternating $d$-linear form} on $W$
is a map $\omega:W^d\to\mathbb F_q$ that is linear in each variable
and vanishes whenever two of its arguments are equal.
For $X=(x_1,\ldots,x_n)\in W^n$ and
$T=\{t_1<\cdots<t_b\}\subseteq[n]$, write
$X_T=(x_{t_1},\ldots,x_{t_b})$, with $X_\emptyset$ denoting the empty tuple.
Given such a form $\omega$ and a family $\mathcal A\subseteq\binom{[n]}d$,
let
\begin{equation}\label{eq:solutions}
	\mathcal X_\omega(\mathcal A)
	=\{X\in W^n:\omega(X_A)=0\text{ for all }A\in\mathcal A\}.
\end{equation}
Permuting the arguments of an alternating form preserves its value
up to sign, and so the condition $\omega(X_A)=0$ is independent
of their order.

To apply our shifting technique, we represent each
$X\in\mathcal X_\omega(\mathcal A)$ by the graph of a linear map.
Let $e_1,\ldots,e_n$ be the standard basis of $V=\mathbb F_q^n$.
In this section and the next, we identify each
$X=(x_1,\ldots,x_n)\in W^n$ with the unique linear map $X:V\to W$
satisfying $X(e_a)=x_a$ for all $a\in[n]$.
The \emph{graph} of the linear map $X$ is the subspace
$\Gamma_X=\{(v,X(v)):v\in V\}$ of $V\oplus W$
(see~\cite[Section~3E, Exercise~1]{Axler}).
Since the linear map $v\mapsto(v,X(v))$ is injective, $\Gamma_X$ is
the $n$-space $\Span{(e_a,x_a):a\in[n]}$.
For every $L\leq V$, we have
$\Gamma_{X|_L}=\Gamma_X\cap(L\oplus W)$.

\begin{proposition}\label{prop:forms}
	Let $n\geq d$, $V=\mathbb F_q^n$ and $\mathcal A\subseteq\binom{[n]}d$.
	Let $\omega$ be an alternating $d$-linear form on a finite-dimensional
	vector space $W$ over $\mathbb F_q$.
	Fix $1\leq i<j\leq n$ and put $H_0=\{v\in V:v_i+v_j=0\}$.
	\begin{itemize}
		\item[\rm(i)] Suppose that $X,U\in\mathcal X_\omega(\mathcal A)$ agree on $H_0$.
		Define the linear map $Y:V\to W$ by $Y|_{H_0}=X|_{H_0}$ and $Y(e_i)=X(e_i)-U(e_i)$. Then $Y\in\mathcal X_\omega(S_{ij}(\mathcal A))$.
		
		\item[\rm(ii)] For $\mathcal D\subseteq\binom{[n]}d$, define
		$\Fc_\omega(\mathcal D)=\{\Gamma_X:X\in\mathcal X_\omega(\mathcal D)\}$.
		Put $H=H_0\oplus W$ and $\alpha=(e_i,0)$.
		Let $\beta$ be any choice of representatives for $\Fc_\omega(\mathcal A)$
		as in Section~\ref{sec:hyperplane}. Then
		\[
		S_{H,\alpha,\beta}(\Fc_\omega(\mathcal A))
		\subseteq\Fc_\omega(S_{ij}(\mathcal A)).
		\]
		In particular, $|\mathcal X_\omega(\mathcal A)|
		\leq|\mathcal X_\omega(S_{ij}(\mathcal A))|$.
	\end{itemize}
\end{proposition}
\begin{proof}
	\textup{(i)}\quad Since $H_0$ is a hyperplane of $V$ and $e_i\notin H_0$, we have
	$V=H_0\oplus\Span{e_i}$, and so $Y$ is uniquely determined.
	Write $X=(x_1,\ldots,x_n)$, $U=(u_1,\ldots,u_n)$ and
	$Y=(y_1,\ldots,y_n)$. Since $X,U$ and $Y$ agree on $H_0$,
	we have $x_a=u_a=y_a$ for all $a\notin\{i,j\}$.
	Evaluating the three maps at $e_j-e_i\in H_0$ yields
	$x_j-x_i=u_j-u_i=y_j-y_i$.
	Using the definition of $Y(e_i)$, we obtain
	\[
	y_i=x_i-u_i=x_j-u_j
	\quad\text{and}\quad
	y_j=y_i+(x_j-x_i)=x_j-u_i.
	\]
	
	By \eqref{eq:solutions}, it remains to show that $\omega(Y_A)=0$ for
	every $A\in S_{ij}(\mathcal A)$. Fix such an $A$ and put
	$T=A\setminus\{i,j\}$. Then $Y_T=X_T=U_T$. If $A=T$, then
	$A\in\mathcal A$ and so $\omega(Y_A)=\omega(X_A)=0$.
	
	Suppose that $|A\cap\{i,j\}|=1$. For each $a\in\{i,j\}$ with
	$T\cup\{a\}\in\mathcal A$, we have $\omega(x_a,Y_T)=\omega(u_a,Y_T)=0$.
	By the definition of shifting, there is at least one such $a$ if $i\in A$,
	and both choices are possible if $j\in A$. Thus $\omega(Y_A)=0$ by
	linearity, using $y_i=x_a-u_a$ in the first case and $y_j=x_j-u_i$
	in the second.
	
	Finally, suppose that $\{i,j\}\subseteq A$. Then $A\in\mathcal A$.
	Since $y_j-y_i=x_j-x_i=u_j-u_i$, alternation and multilinearity give
	\[
	\begin{aligned}
		\omega(y_i,y_j,Y_T)
		=\omega(x_i-u_i,y_j-y_i,Y_T)
		=\omega(x_i,x_j,X_T)-\omega(u_i,u_j,U_T)=0.
	\end{aligned}
	\]
	This completes the proof of (i).
	
	\textup{(ii)}\quad Fix $\beta$ and let $\Gamma_X\in\Fc_\omega(\mathcal A)$.
	To prove the inclusion, it suffices to find
	$U\in\mathcal X_\omega(\mathcal A)$ with $U|_{H_0}=X|_{H_0}$ such that $S_{H,\alpha,\beta}(\Gamma_X)=\Gamma_Y$, where $Y$ is the linear map obtained from $X$ and $U$ as in \textup{(i)}.
	
	Put $P=\Gamma_X\cap H$. Since $(e_i,x_i)\in\Gamma_X\setminus H$,
	we have $\Gamma_X\in\mathcal B(P)$.
	By Lemma~\ref{lem:fibre}, there is a unique
	$\Gamma_U\in\Fc_\omega(\mathcal A)\cap\mathcal B(P)$ such that $S_{H,\alpha,\beta}(\Gamma_U)=P+\Span\alpha$. Since $\Gamma_U\cap H=\Gamma_X\cap H=P$, the restrictions of $U$ and $X$
	to $H_0$ have the same graph, and so $U|_{H_0}=X|_{H_0}$.
	
	The graphs of $X,U$ and $Y$ lie in $\mathcal B(P)$ since the three maps agree on $H_0$.
	For $Z\in\{X,U,Y\}$, we have
	$\Gamma_Z\cap(\alpha+H)=(e_i,Z(e_i))+P$, and so
	$\xi(\Gamma_Z)=(0,Z(e_i))+P$.
	By~\eqref{eq:translation}, the shift translates $\xi(\Gamma_X)$ and $\xi(\Gamma_U)$
	by the same element of $H/P$, possibly zero.
	Our choice of $U$ ensures that this translation sends $\xi(\Gamma_U)$ to
	$\xi(P+\Span\alpha)=0$, and so
	\[
	\xi(S_{H,\alpha,\beta}(\Gamma_X))
	=\xi(\Gamma_X)-\xi(\Gamma_U)
	=(0,x_i-u_i)+P=\xi(\Gamma_Y),
	\]
	where the last equality follows from $Y(e_i)=x_i-u_i$.
	Since $\xi$ is injective on $\mathcal B(P)$, we have $S_{H,\alpha,\beta}(\Gamma_X)=\Gamma_Y$.
	
	By \textup{(i)}, $Y\in\mathcal X_\omega(S_{ij}(\mathcal A))$, and so $S_{H,\alpha,\beta}(\Gamma_X)
	=\Gamma_Y\in\Fc_\omega(S_{ij}(\mathcal A))$. Since $\Gamma_X$ was an arbitrary member of $\Fc_\omega(\mathcal A)$,
	the desired inclusion follows. Distinct solutions $X$ have distinct graphs $\Gamma_X$, and by
	Lemma~\ref{lem:fibre} these graphs have distinct images $\Gamma_Y$
	under $S_{H,\alpha,\beta}$. Hence $X\mapsto Y$ is injective,
	proving the inequality.
\end{proof}

\subsection{Homomorphisms to orthogonality graphs}\label{sec:hom}

For a simple graph $G$ on $[n]$, we have
$\hom(G,O_{q,s})=|\mathcal X_\omega(E(G))|$, where $\omega$ is the
alternating bilinear form defining $O_{q,s}$.
Applying Proposition~\ref{prop:forms}\,\textup{(ii)} with $d=2$ and
$\mathcal A=E(G)$, we obtain the following corollary.

\begin{corollary}\label{cor:homshift}
	Let $q$ be a prime power and $s\geq1$. For every simple
	graph $G$ on $[n]$ and all $1\leq i<j\leq n$, $\hom(G,O_{q,s})\leq\hom(S_{ij}(G),O_{q,s}).$
\end{corollary}

We next give a formula for $\hom(G,O_{q,s})$ when $G$ is shifted.
For any graph $G$ on $[n]$, write $z(G)=(z_1(G),\ldots,z_n(G))$,
where 
\begin{equation}\label{eq:hom-z}
	a_i(G)=|\{j>i:ij\in E(G)\}|
	\quad\text{and}\quad
	z_i(G)=2(n-i)-a_i(G)
	\quad\text{for all }i\in[n].
\end{equation}

\begin{lemma}\label{lem:homcount}
	Let $q$ be a prime power and let $n$ and $s$ be nonnegative integers.
	Let $G$ be a shifted graph on $[n]$ and take $O_{q,0}$ to be the graph
	with a single looped vertex. Then
	\begin{equation}\label{eq:homsum}
		\hom(G,O_{q,s})=\Phi(z(G)), \text{where }
		\Phi(u)=\sum_{\substack{B\subseteq[n], |B|\leq s}}
		q^{\sum_{i\in B}u_i}\prod_{k=0}^{|B|-1}(q^{2s-2k}-1)
		\quad(u\in\mathbb R^n).
	\end{equation}
\end{lemma}
\begin{proof}
	Write $h_s(G)=\hom(G,O_{q,s})$ and put
	$P_{s,r}=\prod_{k=0}^{r-1}(q^{2s-2k}-1)$ for $s\geq r\geq0$ and
	$P_{s,r}=0$ for $r>s$. With this convention we may sum over all
	$B\subseteq[n]$ in \eqref{eq:homsum}.
	We proceed by induction on $n$, simultaneously
	for all $s\geq0$. If $n=0$ or $s=0$, then $\Phi(z(G))=P_{s,0}=1=h_s(G)$.
	
	Assume that $n,s\geq1$. We use the following identities for $r\geq0$.
	\begin{equation}\label{eq:hom-coeff}
		q^{2r}\bigl(P_{s,r}+P_{s,r+1}\bigr)=q^{2s}P_{s,r}
		\quad\text{and}\quad
		P_{s,r+1}=(q^{2s}-1)P_{s-1,r}.
	\end{equation}
	For $r<s$, the two identities follow by separating the last and first
	factors of $P_{s,r+1}$, respectively. For $r=s$, we have
	$P_{s,s+1}=P_{s-1,s}=0$, and for $r>s$ all terms vanish.
	
	Suppose first that $n$ is isolated. Then $G-n$ is shifted and
	$h_s(G)=q^{2s}h_s(G-n)$, since the image of $n$ can be chosen arbitrarily.
	By \eqref{eq:hom-z}, $z_n(G)=0$ and $z_i(G)=z_i(G-n)+2$ for $i\in[n-1]$.
	Pairing the terms indexed by $B$ and $B\cup\{n\}$ in \eqref{eq:homsum}
	and applying \eqref{eq:hom-coeff} and the induction hypothesis, we obtain
	\[
	\begin{aligned}
		\Phi(z(G))
		&=\sum_{B\subseteq[n-1]}q^{2|B|}\bigl(P_{s,|B|}+P_{s,|B|+1}\bigr)
		q^{\sum_{i\in B}z_i(G-n)}\\
		&=q^{2s}\sum_{B\subseteq[n-1]}P_{s,|B|}\,q^{\sum_{i\in B}z_i(G-n)}
		=q^{2s}h_s(G-n)=h_s(G).
	\end{aligned}
	\]
	
	Suppose now that $n$ is not isolated. By shiftedness,
	$\{1,n\}\in E(G)$ and so $1$ is adjacent to every other vertex.
	For each $u\in\mathbb F_q^{2s}$, restriction to $G-1$ gives a bijection
	between homomorphisms $f\colon G\to O_{q,s}$ with $f(1)=u$ and
	homomorphisms from $G-1$ to the subgraph $O_{q,s}[u^\perp]$ induced by
	$u^\perp=\{w\in\mathbb F_q^{2s}:\omega(u,w)=0\}$.
	
	We have $0^\perp=\mathbb F_q^{2s}$. For $u\ne0$,
	$\dim u^\perp=2s-1$ and $(u^\perp)^\perp=\Span u\leq u^\perp$.
	Thus $\omega$ induces a nondegenerate alternating form on the
	$(2s-2)$-dimensional space $u^\perp/\Span u$, whose orthogonality
	graph is isomorphic to $O_{q,s-1}$. Orthogonality depends only on the
	cosets, so each homomorphism from $G-1$ to this graph lifts in $q^{n-1}$
	ways by choosing one of the $q$ representatives independently at each
	vertex. Hence
	\[
	h_s(G)=\sum_{u\in\mathbb F_q^{2s}}\hom(G-1,O_{q,s}[u^\perp])
	=h_s(G-1)+(q^{2s}-1)q^{n-1}h_{s-1}(G-1).
	\]
	
	Relabel the vertices of $G-1$ in increasing order. Then $G-1$ is shifted
	and, by \eqref{eq:hom-z}, $z_1(G)=n-1$ and $z_{i+1}(G)=z_i(G-1)$
	for $i\in[n-1]$. For each $B\subseteq[n-1]$, pair the terms in
	\eqref{eq:homsum} indexed by $\{i+1:i\in B\}$ and
	$\{1\}\cup\{i+1:i\in B\}$. By \eqref{eq:hom-coeff} and the induction
	hypothesis,
	\begin{align*}
		\Phi(z(G))
		&=\sum_{B\subseteq[n-1]}
		\bigl(P_{s,|B|}+q^{n-1}P_{s,|B|+1}\bigr)
		q^{\sum_{i\in B}z_i(G-1)}\\
		&=\sum_{B\subseteq[n-1]}
		\bigl(P_{s,|B|}+(q^{2s}-1)q^{n-1}P_{s-1,|B|}\bigr)
		q^{\sum_{i\in B}z_i(G-1)}\\
		&=h_s(G-1)+(q^{2s}-1)q^{n-1}h_{s-1}(G-1)=h_s(G).
	\end{align*}
	This completes the proof.
\end{proof}

The symmetry and convexity of $\Phi$ suggest comparing the sums of
the $k$ largest entries of $z(G)$ for shifted graphs $G$ on $[n]$ with
$m$ edges. For this comparison we need an upper bound on the number
of edges $ij$ with $i+j>t$.

To obtain this bound, we use the following result on downsets in
the product of two chains. A \emph{downset} contains every pair
below any of its members in the coordinatewise order. The lexicographic
and colexicographic orders compare pairs by their first and second
coordinates, respectively, breaking ties by the other coordinate.

\begin{lemma}[{Kuzmanovski and Radcliffe~\cite[Corollary~4.7]{KR}}]\label{lem:kr}
	Let $b\geq a\geq1$ be integers and let
	$f:\{0,\ldots,a+b-2\}\to\mathbb R$ be strictly increasing.
	Assign each pair $(u,v)$ weight $f(u+v-2)$.
	Among all downsets of a given size in $[a]\times[b]$, the
	lexicographic initial segment has maximum total weight.
	Interchanging the coordinates gives the same conclusion for the
	colexicographic order on $[b]\times[a]$.
\end{lemma}

\ifdim\dimexpr\pagegoal-\pagetotal\relax<8\baselineskip\newpage\fi
\begin{samepage}
	\begin{lemma}\label{lem:diag}
		For a simple graph $H$ on $[n]$, put
		$N_t(H)=|\{ij\in E(H):i<j,\ i+j>t\}|$ for $t\in\mathbb Z$.
		Let $G$ be a shifted graph on $[n]$ with $m$ edges and clique number $c$.
		The following bounds hold for all $t\in\mathbb Z$.
		\begin{itemize}
			\item[\rm(i)] If $n\geq 2c-2$, then $N_t(G)\leq N_t(L_{n,m})$.
			\item[\rm(ii)] If $2c\geq n$, then $N_t(G)\leq N_t(C_{n,m})$.
		\end{itemize}
	\end{lemma}
\end{samepage}
\begin{proof}
	We may assume that $0<m<\binom n2$, so that $2\leq c\leq n-1$.
	Since $G$ is shifted, $[c]$ is a clique. Any edge in $[c,n]$ would
	force $\{c,c+1\}\in E(G)$ and hence make $[c+1]$ a clique.
	Thus $[c,n]$ is independent.
	
	Fix $p\in\{c-1,c\}$, so that $[p]$ is a clique and $[p+1,n]$ is independent.
	Identify each edge $ij$ with the pair $(i,j)$ for $i<j$.
	Put $\mathcal R_p=[p]\times[p+1,n]$. Since $G$ is shifted, the set
	$\mathcal D=E(G)\cap\mathcal R_p$ of edges between the two parts
	is a downset in $\mathcal R_p$ under the coordinatewise order.
	
	Order $\mathcal R_p$ lexicographically if $p<n-p$ and colexicographically
	if $p>n-p$. If $p=n-p$, either order may be used.
	Let $\mathcal D'$ be the initial segment of size $|\mathcal D|$ in the
	chosen order. Replacing $\mathcal D$ by $\mathcal D'$ in $G$ yields
	a graph $G'$ with $m$ edges. Thus
	\begin{equation}\label{eq:rectangle}
		E(G)=\binom{[p]}2\cup\mathcal D
		\quad\text{and}\quad
		E(G')=\binom{[p]}2\cup\mathcal D'.
	\end{equation}
	Both orders extend the coordinatewise order, so $\mathcal D'$ is a
	downset in $\mathcal R_p$. Any pair below a member of $\mathcal D'$
	lies in $\mathcal D'$ or in $\binom{[p]}2$, and so $G'$ is shifted.
	
	Fix $t\in\mathbb Z$. The indicator $\one_{\{i+j>t\}}$ is nondecreasing
	in the rank $i+j-p-2$ of $(i,j)$ in $\mathcal R_p$.
	For $\varepsilon>0$, put $w(i,j)=\one_{\{i+j>t\}}+\varepsilon(i+j)$,
	so that $w$ is a strictly increasing function of the rank.
	Identifying $\mathcal R_p$ with $[p]\times[n-p]$ via $(i,j)\mapsto(i,j-p)$,
	we see from Lemma~\ref{lem:kr} that $\mathcal D'$ has maximum total
	weight among all downsets of size $|\mathcal D|$ in $\mathcal R_p$.
	Hence
	\[
	\sum_{(i,j)\in\mathcal D}w(i,j)\leq
	\sum_{(i,j)\in\mathcal D'}w(i,j).
	\]
	Letting $\varepsilon$ tend to zero, we see that $\mathcal D'$ contains
	at least as many pairs $(i,j)$ with $i+j>t$ as $\mathcal D$ does.
	Since $\mathcal D'$ was chosen independently of $t$, it follows from
	\eqref{eq:rectangle} that
	\begin{equation}\label{eq:diagonal-step}
		N_t(G)\leq N_t(G')\quad\text{for all }t\in\mathbb Z.
	\end{equation}
	
	Let $c'$ be the clique number of $G'$. Since $[p]$ is a clique and
	$[p+1,n]$ is independent in $G'$, we have $c'\in\{p,p+1\}$.
	By shiftedness,
	\[
	c'=p+1\quad\Longleftrightarrow\quad
	[p+1]\text{ is a clique in }G'\quad\Longleftrightarrow\quad
	(p,p+1)\in\mathcal D'.
	\]
	
	\textup{(i)}\quad We proceed by induction on $c$. If $c=2$, then
	$[2,n]$ is independent and, by shiftedness, the neighbours of $1$
	are $2,\ldots,m+1$. Hence $G=L_{n,m}$.
	For $c\geq3$, take $p=c-1$. The assumption $n\geq2c-2$ implies
	$p\leq n-p$, so we use lexicographic order.
	
	If $c'=c=p+1$, then $(p,p+1)\in\mathcal D'$. As this is the first pair
	in the last row of $\mathcal R_p$, $\mathcal D'$ contains the first $p-1$
	rows in full. By \eqref{eq:rectangle}, $E(G')$ consists of all pairs $ij$
	with $i<p$ and an initial segment of the pairs $pj$ with $j>p$.
	Hence $G'=L_{n,m}$. Otherwise $c'=c-1$. Since $n\geq 2c'-2$, the
	induction hypothesis applies to $G'$. Combining either conclusion
	with \eqref{eq:diagonal-step}, we obtain $N_t(G)\leq N_t(G')\leq N_t(L_{n,m})$ for all $t\in\mathbb Z$.
	
	\textup{(ii)}\quad We proceed by induction on $n-c$. If $c=n-1$, then
	$[n-1]$ is a clique and, by shiftedness, the neighbours of $n$ form
	an initial segment of $[n-1]$. Hence $G=C_{n,m}$.
	For $c\leq n-2$, take $p=c$. The assumption $2c\geq n$ implies
	$p\geq n-p$, so we use colexicographic order.
	
	If $c'=c=p$, then $(p,p+1)\notin\mathcal D'$. As this is the last pair
	in the first column of $\mathcal R_p$, $\mathcal D'$ is contained in
	that column. By \eqref{eq:rectangle}, $E(G')$ consists of all pairs $ij$
	with $j\leq p$ and the first $|\mathcal D|$ pairs with $j=p+1$.
	Hence $G'=C_{n,m}$. Otherwise $c'=c+1$. Since $2c'\geq n$ and
	$n-c'=n-c-1$, the induction hypothesis applies to $G'$.
	Combining either conclusion with \eqref{eq:diagonal-step}, we obtain $N_t(G)\leq N_t(G')\leq N_t(C_{n,m})$ for all $t\in\mathbb Z$.
\end{proof}

For $x,y\in\mathbb R^n$, let $x^\downarrow$ and $y^\downarrow$ denote
their nonincreasing rearrangements. We say that $y$ \emph{majorizes} $x$
if $\sum_{h=1}^k x_h^\downarrow\leq\sum_{h=1}^k y_h^\downarrow$ for
every $k\in[n]$, with equality when $k=n$.

\begin{theorem}[Rado~\cite{Rado}]\label{thm:rado}
	Let $x,y\in\mathbb R^n$ and let $y^{(1)},\ldots,y^{(\ell)}$ be the
	distinct vectors obtained by permuting the coordinates of $y$.
	Then $y$ majorizes $x$ if and only if there are real numbers
	$\lambda_1,\ldots,\lambda_\ell\geq0$ with $\sum_{i=1}^{\ell}\lambda_i=1$
	such that $x=\sum_{i=1}^{\ell}\lambda_i y^{(i)}$.
\end{theorem}

\begin{proof}[Proof of Theorem~\ref{thm:hom}]
	By Corollary~\ref{cor:homshift}, we may assume that $G$ is shifted.
	Let $c$ be its clique number. Take $J=L_{n,m}$ if $n\geq2c-2$ and
	$J=C_{n,m}$ otherwise. In the latter case $2c>n$.
	By Lemma~\ref{lem:diag}, this choice of $J$ satisfies
	$N_t(G)\leq N_t(J)$ for every $t\in\mathbb Z$.
	Let $x$ and $y$ be the nonincreasing rearrangements of $z(G)$
	and $z(J)$, respectively. Since $J$ is also shifted, it follows
	from \eqref{eq:homsum} and the symmetry of $\Phi$ that $\hom(G,O_{q,s})=\Phi(x)$ and $\hom(J,O_{q,s})=\Phi(y)$. To establish $\Phi(x)\leq\Phi(y)$, we first show that $y$ majorizes $x$.
	
	For $a\in\mathbb R$, write $a_+=\max\{a,0\}$. Let $H$ be a shifted graph on $[n]$ with $m$ edges
	and let $b\in\mathbb Z$. We count the $m-N_{2n-b}(H)$ edges $ij$ with
	$i+j\leq 2n-b$ by their smaller endpoint $i$.
	Since $H$ is shifted, these edges are precisely the pairs satisfying
	$1\leq j-i\leq a_i(H)$ and $j-i\leq 2(n-i)-b$.
	Thus, by \eqref{eq:hom-z}, the contribution of $i$ is 
	\[
	\min\{a_i(H),(2(n-i)-b)_+\}
	=(2(n-i)-b)_+-(z_i(H)-b)_+.
	\]
	Summing over $i$ and rearranging, we obtain
	\begin{equation}\label{eq:diagonal}
		\sum_{i=1}^n(z_i(H)-b)_+
		=\sum_{i=1}^n(2(n-i)-b)_+-m+N_{2n-b}(H).
	\end{equation}
	
	Fix $k\in[n]$ and put $b=y_k$. Since $x_h-b\leq (x_h-b)_+$ for each $h\in[n]$, we have
	\[
	\sum_{h=1}^k x_h
	\leq kb+\sum_{h=1}^n(x_h-b)_+
	\leq kb+\sum_{h=1}^n(y_h-b)_+
	=\sum_{h=1}^k y_h,
	\]
	where the second inequality follows from \eqref{eq:diagonal} and
	$N_{2n-b}(G)\leq N_{2n-b}(J)$. The equality holds since
	$y_h\geq b$ for $h\leq k$ and $y_h\leq b$ for $h>k$.
	By \eqref{eq:hom-z}, $\sum_{h=1}^n x_h=\sum_{h=1}^n y_h=n(n-1)-m$.
	
	Thus $y$ majorizes $x$. By Theorem~\ref{thm:rado}, we may write
	$x=\sum_{i=1}^{\ell}\lambda_i y^{(i)}$ as a convex combination of permutations of $y$.
	The function $\Phi$ in \eqref{eq:homsum} is convex as a nonnegative linear
	combination of exponentials of linear forms. By convexity and symmetry,
	\[
	\hom(G,O_{q,s})=\Phi(x)
	\leq\sum_{i=1}^{\ell}\lambda_i\Phi(y^{(i)})
	=\Phi(y)=\hom(J,O_{q,s}).
	\]
	This compltes the proof.
\end{proof}

We now turn to Corollary~\ref{cor:multipartite}. Recall that $b(G)$ counts
the complete bipartite and complete tripartite subgraphs of $G$
with all parts nonempty.

\begin{lemma}\label{lem:plane}
	For every simple graph $G$ on $n$ vertices, we have $\hom(\overline G,K_{1,3}^{\circ})=3\cdot2^n-2+6b(G).$
\end{lemma}
\begin{proof}
	Label the vertices of $G$ by $[n]$. Exactly $1+3(2^n-1)=3\cdot2^n-2$ homomorphisms from $\overline G$
	to $K_{1,3}^{\circ}$ use at most one leaf. Indeed, we may map all
	vertices to the centre or map any nonempty subset of $[n]$ to one
	of the three leaves and all remaining vertices to the centre.
	If a homomorphism uses two or three leaves, any two vertices mapped
	to distinct leaves are nonadjacent in $\overline G$ and hence adjacent
	in $G$. Thus the nonempty inverse images of the leaves form the parts
	of a complete bipartite or tripartite subgraph of $G$.
	
	Conversely, fix a subgraph $H$ counted by $b(G)$. Its parts are
	uniquely determined as the vertex sets of the components of $\overline H$.
	A homomorphism giving rise to $H$ must map its parts to distinct
	leaves and all vertices outside $V(H)$ to the centre. Every such
	map is a homomorphism since no edge of $\overline G$ joins distinct
	parts of $H$.
	There are $3\cdot2=6$ such maps if $H$ has two parts and $3!=6$
	if it has three. Hence exactly $6b(G)$ homomorphisms use at least
	two leaves.
\end{proof}

\begin{proof}[Proof of Corollary~\ref{cor:multipartite}]
	We apply Theorem~\ref{thm:hom} with $q=2$ and $s=1$ to the complement
	$\overline G$, which has $m'=\binom n2-m$ edges.
	The relabelling $i\mapsto n+1-i$ sends the lexicographic order
	to the reverse of the colexicographic order. Thus
	$L_{n,m'}\cong\overline{C_{n,m}}$ and
	$C_{n,m'}\cong\overline{L_{n,m}}$.
	Since $O_{2,1}\cong K_{1,3}^{\circ}$, the result follows by applying
	Lemma~\ref{lem:plane} to $G$, $C_{n,m}$ and $L_{n,m}$.
\end{proof}

\section{A sharp weighted extension of the Erd\H{o}s--Hanani theorem}\label{sec:weighted}

In this section we prove Theorem~\ref{thm:weighted} and
Corollary~\ref{cor:minus}. Recall that $k_r(G)$ and $k_r^-(G)$
count induced copies of $K_r$ and $K_r^-$ in $G$, respectively,
whereas $N(G,K_r^-)$ counts all copies of $K_r^-$ in $G$.
Let $r\geq4$. We first use our shifting technique for vector spaces to show that
an $(i,j)$-shift of $G$ does not decrease $k_r(G)+\lambda k_r^-(G)$
for $0\leq\lambda\leq1/2$.
We then show that for $0\leq\lambda\leq1/3$, the colex graph
$C_{n,m}$ maximizes this sum among all shifted graphs with
$n$ vertices and $m$ edges.
\subsection{Shifting pairs of adjacent cliques}\label{sec:coordinate}

For a graph $G$ on $[n]$, denote by $\mathcal K_d(G)$ the family of
vertex sets of its $d$-cliques. Fix $1\leq i<j\leq n$. For
$T\subseteq[n]\setminus\{i,j\}$, write $T_i=T\cup\{i\}$ and $T_j=T\cup\{j\}$.

\begin{lemma}\label{lem:clique-shift}
	Let $G$ be a graph on $[n]$ and $1\leq d\leq n$.
	\begin{itemize}
		\item[\rm(i)] We have $S_{ij}(\mathcal K_d(G))\subseteq\mathcal K_d(S_{ij}(G))$, and so $k_d(S_{ij}(G))\geq k_d(G)$.
		\item[\rm(ii)] If $R\in\mathcal K_d(S_{ij}(G))\setminus S_{ij}(\mathcal K_d(G))$,
		then $R=T_i$ for some $T\subseteq[n]\setminus\{i,j\}$ such that
		neither $T_i$ nor $T_j$ spans a clique in $G$.
	\end{itemize}
\end{lemma}
\begin{proof}
	\textup{(i)}\quad A $d$-set containing both $i$ and $j$ or neither
	of them spans the same number of edges in $G$ and $S_{ij}(G)$.
	Now let $T\subseteq[n]\setminus\{i,j\}$ with $|T|=d-1$.
	The shift leaves $G[T]$ unchanged. Each vertex of $T$ is adjacent to
	$i$ in $S_{ij}(G)$ if and only if it is adjacent to at least one of
	$i,j$ in $G$, and to $j$ if and only if it is adjacent to both.
	Hence $T_i$ spans a clique in $S_{ij}(G)$ if at least one of $T_i,T_j$
	spans a clique in $G$, while $T_j$ does so if and only if both do.
	This proves the required inclusion by the definition of the set shift.
	The inequality follows since shifting preserves the size of a family.
	
	\textup{(ii)}\quad If $R$ contained both $i$ and $j$ or neither of them,
	it would span a clique in $G$ and be fixed by the set shift.
	Thus $R$ contains exactly one of $i,j$.
	Put $T=R\setminus\{i,j\}$. If $R=T_j$, then both $T_i$ and $T_j$
	span cliques in $G$, giving $T_j\in S_{ij}(\mathcal K_d(G))$.
	Hence $R=T_i$. Since $T_i\notin S_{ij}(\mathcal K_d(G))$,
	neither $T_i$ nor $T_j$ spans a clique in $G$.
\end{proof}

Shifting may, however, decrease $k_r^-(G)$. We shall show that
any loss in $k_r^-$ is at most twice the gain in $k_r$. By \eqref{eq:copies}, it suffices to show that the increase in
$N(G,K_r^-)$ is at least $\binom r2-2$ times the increase in $k_r(G)$.
Recall that each copy of $K_r^-$ is the union of a unique
unordered pair of adjacent $(r-1)$-cliques.
By Lemma \ref{lem:clique-shift} (i), the $(i,j)$-shift on $\mathcal K_{r-1}(G)$
maps each of these cliques to a clique in $S_{ij}(G)$.
The two images need not be adjacent.
For instance, if both cliques contain $j$ and neither contains $i$,
the shift may replace $j$ by $i$ in just one of them, reducing
the size of their intersection from $r-2$ to $r-3$.
To shift the two cliques together, we represent the pair
by a single subspace.

Consider two adjacent $(r-1)$-cliques in $G$ with vertex sets
$B\cup\{x\}$ and $B\cup\{y\}$, where $|B|=r-2$ and $x,y$ are
distinct vertices outside $B$.
In $V=\mathbb F_q^n$, write $V_I=\Span{e_a:a\in I}$ for
$I\subseteq[n]$.
For $q=2$, we represent the common vertices by $V_B$ and the
two remaining vertices by the single vector $e_x+e_y$.
This gives the $(r-1)$-space
\begin{equation}\label{eq:pair-space}
	F=V_B+\Span{e_x+e_y}\leq\mathbb F_2^n.
\end{equation}

To recover the two cliques from $F$, we ask which sets of $r-1$
coordinates uniquely determine every vector in $F$.
By \eqref{eq:pair-space}, the $r-2$ coordinates indexed by $B$
and the common value of the $x$- and $y$-coordinates can be
chosen independently. All other coordinates are zero.
Thus we must include all indices in $B$, and either $x$ or $y$
can be the remaining index. The two possible index sets are
precisely the vertex sets of the two cliques.

More generally, let $q$ be any prime power and $F$ a $k$-space
in $\mathbb F_q^n$.
A $k$-set $D\subseteq[n]$ is a \emph{coordinate basis} of $F$
if the coordinates indexed by $D$ uniquely determine every vector in $F$.
Since $u,v\in F$ agree on $D$ exactly when
$u-v\in V_{[n]\setminus D}$, the family of coordinate bases of $F$ is
\begin{equation}\label{eq:coordinate-bases}
	\mathcal B_F=\left\{D\in\binom{[n]}k:
	F\cap V_{[n]\setminus D}=\{0\}\right\}.
\end{equation}
In particular, for $F$ in \eqref{eq:pair-space}, we have
$\mathcal B_F=\{B\cup\{x\},B\cup\{y\}\}$.

We shall shift the family of all $(r-1)$-spaces $F\leq\mathbb F_2^n$ with
$\mathcal B_F\subseteq\mathcal K_{r-1}(G)$.
This family includes the coordinate subspaces needed as representatives.
More generally, for $\mathcal D\subseteq\binom{[n]}k$, put
\begin{equation}\label{eq:lift}
	\mathcal L_q(\mathcal D)
	=\left\{F\in\qb Vk:\mathcal B_F\subseteq\mathcal D\right\}.
\end{equation}

\begin{corollary}\label{cor:coordinate-shift}
	Let $n\geq k$, $V=\mathbb F_q^n$ and $\mathcal D\subseteq\binom{[n]}k$.
	Fix $1\leq i<j\leq n$ and put $H_0=\{v\in V:v_i+v_j=0\}$. Let $\beta$ be any choice of representatives for $\mathcal L_q(\mathcal D)$
	as in Section~\ref{sec:hyperplane}. Then
	\[
	S_{H_0,e_i,\beta}(\mathcal L_q(\mathcal D))
	\subseteq\mathcal L_q(S_{ij}(\mathcal D)).
	\]
	In particular, $|\mathcal L_q(\mathcal D)|\leq
	|\mathcal L_q(S_{ij}(\mathcal D))|$.
\end{corollary}
\begin{proof}
	If $k=n$, then $\qb Vn=\{V\}$ and $\binom{[n]}n=\{[n]\}$, and so both shifts fix their respective families. 
	
	Now suppose that $k<n$ and put $W=\mathbb F_q^{n-k}$.
	To apply Proposition~\ref{prop:forms}\,\textup{(i)}, we first
	characterize coordinate bases in terms of determinants. Let $X:V\to W$ be a surjective linear map and put $F=\ker X$.
	As in Section~\ref{sec:vanish}, write $x_a=X(e_a)$ for $a\in[n]$.
	We regard the determinant as an alternating $(n-k)$-linear form on $W$.
	
	Fix $D\in\binom{[n]}k$. Since the vectors $e_a$ with
	$a\in[n]\setminus D$ form a basis of $V_{[n]\setminus D}$
	and $\dim W=n-k$, it follows from \eqref{eq:coordinate-bases} that
	\[
	\begin{aligned}
		D\in\mathcal B_F
		\Longleftrightarrow F\cap V_{[n]\setminus D}=\{0\}
		\Longleftrightarrow X_{[n]\setminus D}\text{ is a basis of }W
		\Longleftrightarrow \det(X_{[n]\setminus D})\ne0.
	\end{aligned}
	\]
	Thus $\mathcal B_F\subseteq\mathcal D$ if and only if
	$\det(X_{[n]\setminus D})=0$ for every $k$-set $D\notin\mathcal D$. Define the $(n-k)$-uniform family $\mathcal A(\mathcal D)=
	\left\{[n]\setminus D:D\in\binom{[n]}k\setminus\mathcal D\right\}$.
	By \eqref{eq:solutions} and \eqref{eq:lift},
	\begin{equation}\label{eq:complementary}
		\ker X\in\mathcal L_q(\mathcal D)
		\quad\Longleftrightarrow\quad
		X\in\mathcal X_{\det}(\mathcal A(\mathcal D)).
	\end{equation}
	For $T\in\binom{[n]\setminus\{i,j\}}{k-1}$, put $R=[n]\setminus(T\cup\{i,j\})$.
	Since $R_j=[n]\setminus T_i$ and $R_i=[n]\setminus T_j$, we have
	\[
	T_j\in\mathcal D\ \text{and}\ T_i\notin\mathcal D
	\quad\Longleftrightarrow\quad
	R_j\in\mathcal A(\mathcal D)\ \text{and}\ R_i\notin\mathcal A(\mathcal D).
	\]
	It follows that $\mathcal A(S_{ij}(\mathcal D))=S_{ij}(\mathcal A(\mathcal D))$.
	
	Fix $F\in\mathcal L_q(\mathcal D)$. Suppose first that $F\leq H_0$.
	Since $S_{H_0,e_i,\beta}(F)=F$, it suffices to show that
	$\mathcal B_F\subseteq S_{ij}(\mathcal D)$.
	For every $v\in F$ we have $v_j=-v_i$, and so the coordinates
	indexed by $T_i$ determine those indexed by $T_j$.
	Thus $T_j\in\mathcal B_F$ implies $T_i\in\mathcal B_F\subseteq\mathcal D$.
	By the definition of $S_{ij}$, no member of $\mathcal B_F$ is
	removed from $\mathcal D$.
	
	Suppose now that $F\nsubseteq H_0$ and put $A=F\cap H_0$.
	Then $\dim A=k-1$ and $F\in\mathcal B(A)$.
	By Lemma~\ref{lem:fibre}, there is a unique
	$F_0\in\mathcal L_q(\mathcal D)\cap\mathcal B(A)$ such that
	$S_{H_0,e_i,\beta}(F_0)=A+\Span{e_i}$.
	Write $F=A+\Span{e_i+v}$ and $F_0=A+\Span{e_i+w}$ with $v,w\in H_0$.
	By \eqref{eq:translation}, the shift acts on $v+A$ and $w+A$
	by the same translation of $H_0/A$.
	This translation sends $w+A$ to zero and so sends $v+A$ to $(v-w)+A$.
	Hence $S_{H_0,e_i,\beta}(F)=A+\Span{e_i+v-w}$.
	
	Since $\dim H_0-\dim A=n-k=\dim W$, we may choose a surjective
	linear map $L:H_0\to W$ with kernel $A$.
	For each $z\in H_0$, we have $V=H_0\oplus\Span{e_i+z}$, and so $L$
	has a unique linear extension $L_z:V\to W$ satisfying $L_z(e_i+z)=0$.
	Then $L_z$ is surjective with kernel $A+\Span{e_i+z}$ and satisfies
	$L_z(e_i)=-L(z)$.
	Put $X=L_v$ and $U=L_w$. It follows from $\ker X=F$ and $\ker U=F_0$ that
	$X,U\in\mathcal X_{\det}(\mathcal A(\mathcal D))$ by~\eqref{eq:complementary}.
	
	Since $X$ and $U$ both extend $L$, we may apply
	Proposition~\ref{prop:forms}\,\textup{(i)} to $X$ and $U$.
	The resulting map $Y\in\mathcal X_{\det}(S_{ij}(\mathcal A(\mathcal D)))$
	satisfies $Y|_{H_0}=L$ and $Y(e_i)=X(e_i)-U(e_i)$.
	Since $v,w\in H_0$, 
	\[
	\begin{aligned}
		Y(e_i+v-w)
		=X(e_i)-U(e_i)+L(v-w)
		=X(e_i+v)-U(e_i+w)=0.
	\end{aligned}
	\]
	Thus $Y=L_{v-w}$ by the uniqueness of the extension.
	
	In particular, $Y$ is surjective.
	Since $S_{ij}(\mathcal A(\mathcal D))=\mathcal A(S_{ij}(\mathcal D))$,
	we have $Y\in\mathcal X_{\det}(\mathcal A(S_{ij}(\mathcal D)))$.
	It follows from \eqref{eq:complementary} that
	\[
	S_{H_0,e_i,\beta}(F)=A+\Span{e_i+v-w}
	=\ker Y\in\mathcal L_q(S_{ij}(\mathcal D)).
	\]
	This proves the inclusion. By Lemma~\ref{lem:fibre},
	$S_{H_0,e_i,\beta}$ is injective on $\mathcal L_q(\mathcal D)$,
	and so the inequality follows.
\end{proof}

\begin{samepage}
	We now return to the weighted count $k_r+\lambda k_r^-$.
	The following lemma also holds for $r=3$.
	
	\begin{lemma}\label{cor:adjacent}
		Let $n\geq r\geq3$ and let $G$ be a simple graph on $[n]$.
		For all $1\leq i<j\leq n$, we have
		\[
		N(S_{ij}(G),K_r^-)-N(G,K_r^-)
		\geq\left(\binom r2-2\right)\bigl(k_r(S_{ij}(G))-k_r(G)\bigr)\geq0.
		\]
		In particular, for every real $\lambda$ with $0\leq\lambda\leq1/2$,
		an $(i,j)$-shift does not decrease $k_r+\lambda k_r^-$.
	\end{lemma}
\end{samepage}
\begin{proof}
	For a graph $H$ on $[n]$, let $\mathcal P(H)$ consist of all unordered
	pairs $\{C,D\}$ with $C,D\in\mathcal K_{r-1}(H)$ and $|C\cap D|=r-2$.
	Thus $|\mathcal P(H)|=N(H,K_r^-)$.
	Let $\sigma=(i\,j)$ act on $[n]$ and on the coordinates of $\mathbb F_2^n$.
	For $P=\{C,D\}$, write $\sigma P=\{\sigma(C),\sigma(D)\}$.
	We first construct an injection \mbox{$\varphi:\mathcal P(G)\to\mathcal P(S_{ij}(G))$}
	such that
	\begin{equation}\label{eq:pair-injection}
		\varphi(P)\in\{P,\sigma P\}\quad\text{for all }P\in\mathcal P(G).
	\end{equation}
	
	Put $H_0=\{v\in\mathbb F_2^n:v_i+v_j=0\}$. Consider the shift
	$S=S_{H_0,e_i,\beta}$ of $\mathcal L_2(\mathcal K_{r-1}(G))$.
	By Corollary~\ref{cor:coordinate-shift} and Lemma \ref{lem:clique-shift} (i),
	for any choice of representatives $\beta$ we have
	\[
	\mathcal B_{S(F)}\subseteq S_{ij}(\mathcal K_{r-1}(G))
	\subseteq\mathcal K_{r-1}(S_{ij}(G))
	\quad\text{for all }F\in\mathcal L_2(\mathcal K_{r-1}(G)).
	\]
	Recall from \eqref{eq:translation} that $S$ fixes every member of
	$\mathcal L_2(\mathcal K_{r-1}(G))$ outside the subfamily $\Cc$ to be shifted.
	If $F$ represents $P$ as in \eqref{eq:pair-space}, then
	$\mathcal B_F=P$ and $\mathcal B_{\sigma F}=\sigma P$.
	Thus, to obtain \eqref{eq:pair-injection} with $\varphi(P)=\mathcal B_{S(F)}$,
	it suffices to choose $\beta$ so that $S(F)=\sigma F$ for every such $F\in\Cc$.
	
	Let $F\in\Cc$ and put $A=F\cap H_0$.
	Since $\sigma$ fixes $H_0$ pointwise and $\sigma v=v+e_i+e_j$
	for $v\notin H_0$, we have $\xi(\sigma F)=\xi(F)+(e_i+e_j+A)$.
	By \eqref{eq:translation}, $\xi(S(F))=\xi(F)-\xi(\beta_F)$.
	Hence, over $\mathbb F_2$,
	\begin{equation}\label{eq:pair-representative}
		S(F)=\sigma F
		\quad\Longleftrightarrow\quad \xi(\beta_F)=e_i+e_j+A
		\quad\Longleftrightarrow\quad \beta_F=A+\Span{e_j}.
	\end{equation}
	
	Now suppose that $F=V_B+\Span{e_x+e_y}$ as in \eqref{eq:pair-space}.
	As $F\in\Cc$, $A+\Span{e_i}\notin\mathcal L_2(\mathcal K_{r-1}(G))$.
	Thus $i\notin B$, for otherwise $F=A+\Span{e_i}$.
	If $j\in B$, then $A+\Span{e_j}=F$. Suppose that $j\notin B$.
	Then $V_B\leq A$ and $\dim V_B=\dim A=r-2$, so $A=V_B$.
	Since $F\nsubseteq H_0$, exactly one of $x,y$ lies in $\{i,j\}$, say $x$.
	Now $A+\Span{e_x}=V_{B\cup\{x\}}\in\mathcal L_2(\mathcal K_{r-1}(G))$,
	since its only coordinate basis is $B\cup\{x\}\in\mathcal K_{r-1}(G)$. Hence $x=j$.
	In either case, $A+\Span{e_j}$ meets $H_0$ in $A$ and so lies in the block of $F$.
	This choice depends only on $A$. With this representative, $S=\sigma$ on the entire block
	by \eqref{eq:pair-representative}. We choose the remaining representatives arbitrarily.
	
	For $P\in\mathcal P(G)$, let $F$ be the space representing $P$
	in \eqref{eq:pair-space}. With this choice of $\beta$, we have $S(F)\in\{F,\sigma F\}$
	by \eqref{eq:translation} and \eqref{eq:pair-representative}.
	Thus $\varphi(P)=\mathcal B_{S(F)}\in\{P,\sigma P\}$, as required in
	\eqref{eq:pair-injection}.
	In particular, the two members of $\varphi(P)$ meet in $r-2$ vertices.
	Since both belong to $\mathcal K_{r-1}(S_{ij}(G))$, we have
	$\varphi(P)\in\mathcal P(S_{ij}(G))$.
	Moreover, $\varphi(P)$ uniquely determines $S(F)$, since $S(F)$
	is again of the form \eqref{eq:pair-space}.
	By Lemma~\ref{lem:fibre}, $S(F)$ in turn determines $F$ and hence $P$.
	Thus $\varphi$ is injective.
	
	We group the pairs outside the image of $\varphi$ by their union.
	Put $\mathcal R=\mathcal K_r(S_{ij}(G))\setminus S_{ij}(\mathcal K_r(G))$.
	By Lemma \ref{lem:clique-shift} (i) and $|S_{ij}(\mathcal K_r(G))|=k_r(G)$,
	we have $|\mathcal R|=k_r(S_{ij}(G))-k_r(G)\geq0$.
	Fix $R\in\mathcal R$. By Lemma~\ref{lem:clique-shift}\,\textup{(ii)},
	we have $R=T_i$ and $\sigma(R)=T_j$ for some $T\subseteq[n]\setminus\{i,j\}$,
	and neither $T_i$ nor $T_j$ spans a clique in $G$.
	
	\begin{samepage}
		Each of $G[T_i]$ and $G[T_j]$ therefore contains at most one copy of $K_r^-$.
		If $P=\{C,D\}\in\mathcal P(G)$ and $\varphi(P)$ has union $R$,
		then $C\cup D\in\{R,\sigma(R)\}=\{T_i,T_j\}$ by \eqref{eq:pair-injection}.
		Hence at most two of the $\binom r2$ pairs in $\mathcal P(S_{ij}(G))$
		with union $R$ lie in the image of $\varphi$.
		Summing over $R\in\mathcal R$ and using the injectivity of $\varphi$, we obtain
		\[
		N(S_{ij}(G),K_r^-)-N(G,K_r^-)
		=|\mathcal P(S_{ij}(G))\setminus\varphi(\mathcal P(G))|
		\geq\left(\binom r2-2\right)|\mathcal R|.
		\]
	\end{samepage}
	
	By \eqref{eq:copies}, the first inequality in the lemma is equivalent to
	\[
	k_r^-(G)-k_r^-(S_{ij}(G))\leq 2\bigl(k_r(S_{ij}(G))-k_r(G)\bigr).
	\]
	Thus, for $0\leq\lambda\leq1/2$, any loss in $\lambda k_r^-$ is at most the gain in $k_r$.
\end{proof}

The coefficient $\binom r2-2$ in Lemma~\ref{cor:adjacent} is sharp for every
$r\geq3$. Indeed, let $G$ be obtained from the complete graph on $[r+1]$
by deleting the edges $13$ and $24$. The only missing edges of $S_{12}(G)$
are $23$ and $24$. Counting $r$-sets according to the omitted vertex,
we see that $k_r$ increases from $0$ to $1$ and $k_r^-$ decreases from $4$ to $2$.
By \eqref{eq:copies}, the increase in $N(G,K_r^-)$ is exactly $\binom r2-2$.
This shift also decreases $k_r+\lambda k_r^-$ whenever $\lambda>1/2$.

\subsection{From shifted graphs to the colex graph}\label{sec:adjacent}

The example preceding Theorem~\ref{thm:weighted} shows that for $\lambda>1/3$
the colex graph need not be extremal even among shifted graphs.
For a graph $G$ and a real number $\lambda$, write $W_{\lambda,r}(G)=k_r(G)+\lambda k_r^-(G)$.
We prove the theorem by induction on $n$, simultaneously for all $r\geq4$.
The induction step involves both $W_{\lambda,r}$ and $W_{\lambda,r-1}$ on graphs of order $n-1$.
Since the inequality can fail for $r=3$ when $\lambda>0$,
we first treat the case $r=4$ for shifted graphs.

\begin{lemma}\label{lem:four}
	Let $G$ be a shifted graph on $[n]$ with $m$ edges. For every
	$0\leq\lambda\leq1/3$, we have $W_{\lambda,4}(G)\leq W_{\lambda,4}(C_{n,m})$.
\end{lemma}
\begin{proof}
	Let $c$ be the clique number of $G$. We may assume $3\leq c<n$,
	since $W_{\lambda,4}(G)=0$ if $c\leq2$ and $G=C_{n,m}$ if $c=n$.
	As in the proof of Lemma~\ref{lem:diag}, $[c]$ is a clique and $[c,n]$
	is independent. By shiftedness, $N_G(c+i)=[d_i]$ for $i\in[n-c]$,
	where $c-1\geq d_1\geq\cdots\geq d_{n-c}\geq0$.
	
	Put $d=(d_1,\ldots,d_{n-c})$ and write
	$R=m-\binom c2=\sum_i d_i=\ell c+u$ with $0\leq u<c$.
	Since $R\leq(n-c)(c-1)$, we have $\ell<n-c$.
	Let $G^*$ be obtained from $G$ by replacing the $R$ edges between
	$[c]$ and $[c+1,n]$ by the first $R$ such edges in colex order.
	Then $N_{G^*}(c+i)=[d_i^*]$ for $i\in[n-c]$, where
	\[
	d^*=(\underbrace{c,\ldots,c}_{\ell},u,0,\ldots,0).
	\]
	The graph $G^*$ is shifted and has $m$ edges. If $\ell=0$, then
	$G^*=C_{n,m}$. Otherwise $[c+1]$ is a clique and $[c+1,n]$ is
	independent, so the clique number increases by one. Thus it suffices
	to show that $W_{\lambda,4}(G)\leq W_{\lambda,4}(G^*)$.
	
	For each $j\in[n-c]$, the $d_j$ neighbours of $c+j$ form a clique.
	Each of the $c+j-1-d_j$ vertices in $[c+j-1]\setminus[d_j]$ is adjacent
	to all of $[d_j]$, since $[c]$ is a clique and $[d_j]\subseteq[d_i]$
	for $i<j$. Thus a $4$-set with largest vertex $c+j$ induces a $K_4$
	or a $K_4^-$ precisely when it contains three or two neighbours of
	$c+j$, respectively. Counting by the largest vertex, we obtain
	\[
	k_4(G)=\binom c4+\sum_j\binom{d_j}3
	\quad\text{and}\quad
	k_4^-(G)=\sum_j(c+j-1-d_j)\binom{d_j}2.
	\]
	Since $3\binom{x}3=(x-2)\binom{x}2$, we have $3k_4(G)+k_4^-(G)=3\binom c4+P(d)$, where $P(a)=\sum_j(c+j-3)\binom{a_j}2$. The same formulas hold for $G^*$ with $d$ replaced by $d^*$,
	since $[c]$ is a clique and $[d_j^*]\subseteq[d_i^*]$ for $i<j$.
	It follows that
	\[
	W_{\lambda,4}(G^*)-W_{\lambda,4}(G)
	=(1-3\lambda)\bigl(k_4(G^*)-k_4(G)\bigr)
	+\lambda\bigl(P(d^*)-P(d)\bigr).
	\]
	Since $0\leq\lambda\leq1/3$, it remains to show that
	$k_4(G^*)\geq k_4(G)$ and $P(d^*)\geq P(d)$.
	
	Since $\sum_i(d_i^*-d_i)=0$, for any real numbers
	$b_1\geq\cdots\geq b_{n-c}$ we have
	\begin{equation}\label{eq:four-weights}
		\begin{aligned}
			\sum_i b_i(d_i^*-d_i)
			&=\sum_i(b_i-b_{\ell+1})(d_i^*-d_i)\\
			&=\sum_{i\leq\ell}(b_i-b_{\ell+1})(c-d_i)
			+\sum_{i>\ell+1}(b_{\ell+1}-b_i)d_i\geq0.
		\end{aligned}
	\end{equation}
	Since $\binom{t+1}3-\binom t3=\binom t2$ is nondecreasing in $t$,
	we have $\binom{x}3-\binom{y}3\geq(x-y)\binom{y}2$ for all
	nonnegative integers $x,y$. Applying \eqref{eq:four-weights} with $b_i=\binom{d_i}2$,
	we obtain
	\[
	k_4(G^*)-k_4(G)
	=\sum_i\left(\binom{d_i^*}3-\binom{d_i}3\right)
	\geq\sum_i\binom{d_i}2(d_i^*-d_i)\geq0.
	\]
	
	The weights $c+j-3$ in $P(a)$ increase with $j$. To compare $P(d^*)$
	and $P(d)$, we write the part involving $j-1$ as a sum over pairs.
	For $a\in\{d,d^*\}$, let $p=|\{i:a_i>0\}|$. Then
	\[
	P(a)=(c-2)\sum_i\binom{a_i}2+\sum_{1\leq i<j\leq p}\binom{a_j}2.
	\]
	For $1\leq i<j\leq p$, we have
	$4\binom{a_j}2+(a_i-a_j)(2a_j-1)=a_i(a_j-1)+a_j(a_i-1)$.
	Summing over these pairs, we obtain
	\begin{align}
		4P(a)+\sum_{1\leq i<j\leq p}(a_i-a_j)(2a_j-1)
		&=4(c-2)\sum_i\binom{a_i}2 
		+\sum_{1\leq i<j\leq p}\bigl(a_i(a_j-1)+a_j(a_i-1)\bigr) \nonumber\\
		&=4(c-2)\sum_i\binom{a_i}2+\sum_{i=1}^p(R-a_i)(a_i-1) \nonumber\\
		&=(4c-10)\sum_i\binom{a_i}2+R(R-p). \label{eq:paircost}
	\end{align}
	
	Since $a_i\leq c$, we have $p\geq\lceil R/c\rceil$, with equality
	for $d^*$. The sum on the left of \eqref{eq:paircost} is nonnegative.
	For $d^*$, it vanishes if $u=0$, and otherwise only the $\ell$ pairs
	$(c,u)$ contribute. Using $2\sum_i\binom{a_i}2=\sum_i a_i^2-R$
	and comparing \eqref{eq:paircost} for $d^*$ and $d$, we obtain
	\begin{equation}\label{eq:four-gain}
		4\bigl(P(d^*)-P(d)\bigr)
		\geq(2c-5)\sum_i\bigl((d_i^*)^2-d_i^2\bigr)
		-\ell(c-u)\max\{2u-1,0\}.
	\end{equation}
	Applying \eqref{eq:four-weights} first with $b_i=d_i$ and then with
	$b_i=d_i^*$, and using $d_i\leq c-1$, we have
	\[
	\begin{aligned}
		\sum_i\bigl((d_i^*)^2-d_i^2\bigr)
		&\geq\sum_i d_i^*(d_i^*-d_i)
		=(c-u)\sum_{i\leq\ell}(c-d_i)+u\sum_{i>\ell+1}d_i
		\geq\ell(c-u).
	\end{aligned}
	\]
	If $u\leq c-2$, it follows from \eqref{eq:four-gain} that
	\[
	4\bigl(P(d^*)-P(d)\bigr)
	\geq\ell(c-u)\bigl(2c-5-\max\{2u-1,0\}\bigr)\geq0.
	\]
	
	If $u=c-1$, then $d_{\ell+1}\leq u$, and we have the stronger bound
	\[
	\sum_i d_i^*(d_i^*-d_i)
	=c\sum_{i\leq\ell}(c-d_i)+u(u-d_{\ell+1})\geq\ell c.
	\]
	Substituting this bound into \eqref{eq:four-gain}, we obtain
	\[
	4\bigl(P(d^*)-P(d)\bigr)
	\geq\ell\bigl(c(2c-5)-(2c-3)\bigr)
	=\ell(c-3)(2c-1)\geq0.
	\]
	Hence $W_{\lambda,4}(G)\leq W_{\lambda,4}(G^*)$.
	At each step we either obtain $C_{n,m}$ or increase the clique number,
	so the result follows by iteration.
\end{proof}

\begin{proof}[Proof of Theorem~\ref{thm:weighted}]
	Since $G-1$ may have fewer edges than $C_{n,m}-1$,
	we prove by induction on $n$ that for every graph $G$ on $[n]$,
	all $r\geq4$, all $0\leq m\leq\binom n2$,
	and all $0\leq\lambda\leq1/3$,
	\begin{equation}\label{eq:weighted-induction}
		|E(G)|\leq m\quad\Longrightarrow\quad W_{\lambda,r}(G)\leq W_{\lambda,r}(C_{n,m}).
	\end{equation}
	The assertion is immediate if $r>n$ or $m=0$. An $r$-set missing no edges,
	one edge or at least two edges contributes $1$, $\lambda$ or $0$, respectively. Thus adding edges does not decrease $W_{\lambda,r}$, and by Lemma~\ref{cor:adjacent}
	neither does shifting. Since shifts preserve the number of edges,
	we may assume that $|E(G)|=m$ and that $G$ is shifted.
	The case $r=4$ now follows from Lemma~\ref{lem:four}, so suppose that $5\leq r\leq n$.
	
	Let $H\in\{G,C_{n,m}\}$. The $r$-sets avoiding $1$
	contribute $W_{\lambda,r}(H-1)$ to $W_{\lambda,r}(H)$.
	Each remaining $r$-set can be written uniquely as $T\cup\{1\}$
	with $T\in\binom{[2,n]}{r-1}$.
	Since $H$ is shifted, $1$ is adjacent to every nonisolated vertex in $[2,n]$.
	If $T$ contains no isolated vertex of $H$, then $H[T]$ and $H[T\cup\{1\}]$
	have the same missing edges. Otherwise each of these graphs is missing
	at least $r-2\geq3$ edges.
	In either case, $T\cup\{1\}$ contributes as much to $W_{\lambda,r}(H)$
	as $T$ does to $W_{\lambda,r-1}(H-1)$. Summing over $T$, we obtain
	\begin{equation}\label{eq:weighted-deletion}
		W_{\lambda,r}(H)=W_{\lambda,r}(H-1)+W_{\lambda,r-1}(H-1).
	\end{equation}
	
	Let $p$ be the number of nonisolated vertices of $G$.
	Since $m\leq\binom p2$, the first $m$ pairs in colex order
	belong to $\binom{[p]}2$. Thus $d_{C_{n,m}}(1)\leq p-1=d_G(1)$ and so
	\[
	|E(G-1)|=m-d_G(1)\leq m-d_{C_{n,m}}(1)=|E(C_{n,m}-1)|.
	\]
	As $E(C_{n,m}-1)$ is an initial segment of the colex order on
	$\binom{[2,n]}2$, $C_{n,m}-1$ is a colex graph up to relabelling.
	Since $r-1\geq4$, we may apply the induction hypothesis
	\eqref{eq:weighted-induction} to $G-1$ for both $r$ and $r-1$,
	with $m$ replaced by $|E(C_{n,m}-1)|$.
	Using \eqref{eq:weighted-deletion} for $G$ and $C_{n,m}$, we obtain
	\begin{align*}
		W_{\lambda,r}(G)
		=W_{\lambda,r}(G-1)+W_{\lambda,r-1}(G-1)
		\leq W_{\lambda,r}(C_{n,m}-1)+W_{\lambda,r-1}(C_{n,m}-1)=W_{\lambda,r}(C_{n,m}).
	\end{align*}
	This completes the proof.
\end{proof}

\begin{proof}[Proof of Corollary~\ref{cor:minus}]
	By \eqref{eq:copies} and Theorem~\ref{thm:weighted} with $\lambda=1/\binom r2\leq1/3$,
	$C_{n,m}$ maximizes $N(G,K_r^-)$ among all graphs $G$ with $n$ vertices and $m$ edges. For fixed $m$, increasing $n$ only adds
	isolated vertices to $C_{n,m}$. Since $K_r^-$ has no isolated vertices, this maximum is independent
	of $n$. Hence $N(m,K_r^-)=N(C_{n,m},K_r^-)$ whenever $\binom n2\geq m$.
	
	Write $m=\binom a2+b$ with $0\leq b<a$.
	Since $m<\binom{a+1}2$, we may take $n=a+1$.
	In $C_{n,m}$, the vertices of $[a]$ form a clique and the
	neighbourhood of $a+1$ is $[b]$.
	For $T\in\binom{[a]}{r-1}$, the subgraph induced by $T\cup\{a+1\}$
	is therefore missing exactly $|T\setminus[b]|$ edges.
	Hence $k_r(C_{n,m})=\binom ar+\binom b{r-1}$ and
	$k_r^-(C_{n,m})=(a-b)\binom b{r-2}$.
	The result follows from \eqref{eq:copies}.
\end{proof}

\section{Numerical estimates}\label{sec:est}
Put $x=q^{-1}$. For $a,b\geq0$, write
\[
P(a,b):=q^{-ab}\qb{a+b}a
=\prod_{v=1}^a\frac{1-x^{b+v}}{1-x^v}
=\frac{Z_a Z_b}{Z_{a+b}}
\quad\text{where}\quad Z_a=\prod_{v=1}^a(1-x^v)^{-1}.
\]
In particular, $Z_0=1$ and $P(a,0)=P(0,b)=1$.
\begin{lemma}\label{lem:gaussian}
	Let $a,b\geq0$.
	\begin{itemize}
		\item[\rm(i)] $P(a,b)$ is symmetric and nondecreasing in each argument.
		It is strictly increasing in either argument when the other is positive. Also $P(a,b)\leq\min\{Z_a,Z_b\}$
		and $P(a,b)<Z_a$ if $a>0$.
		\item[\rm(ii)] $Z_1\leq2$, $Z_2\leq8/3$ and $Z_a<7/2$.
	\end{itemize}
\end{lemma}
\begin{proof}
	\textup{(i)}\quad The expression $Z_aZ_b/Z_{a+b}$ is symmetric in $a$ and $b$.
	For $a>0$, each numerator in the product for $P(a,b)$ increases strictly
	with $b$ and is less than one.
	
	\textup{(ii)}\quad Each $Z_a$ is largest when $x=1/2$.
	Then $Z_0=1$, $Z_1=2$ and $Z_2=8/3$. For $a\geq3$, 
	\[
	\frac1{Z_a}=\frac{21}{64}\prod_{v=4}^a(1-2^{-v})
	\geq\frac{21}{64}\left(1-\sum_{v=4}^a2^{-v}\right)
	\geq\frac{147}{512}>\frac27.\qedhere
	\]
\end{proof}

For the rest of this section, let $r\geq2$, $n\geq k\geq t$ and
$(r-1)n>rk-t$. Write $k-t=(r-1)j+\ell$ with $0\leq\ell\leq r-2$,
so $j<n-k$. For $0\leq i\leq j$, we extend the notation of
Section~\ref{sec:wise} to $r=2$ by writing
\[
w_i=q^{k(n-k)-(n-k-i)(t+(r-1)i)}
\quad\text{and}\quad
\mathcal D_i=\mathcal A_i(t)\setminus\mathcal A_i(t+1).
\]

\ifdim\dimexpr\pagegoal-\pagetotal\relax<8\baselineskip\newpage\fi
\begin{lemma}\label{lem:counts}
	Let $r\geq2$, $n\geq k\geq t$ and $(r-1)n>rk-t$.
	Put $j=\lfloor(k-t)/(r-1)\rfloor$, fix $i\in[0,j]$ and set $u=t+(r-1)i$.
	\begin{itemize}
		\item[\rm(i)] $|\mathcal A_i^*(t)|/w_i=P(i,u)P(n-k-i,k-u)$ and
		$|\mathcal A_i(t)|/w_i\leq P(i,k)P(n-k-i,k-u)$, with equality in the latter bound if and only if $i=0$ or $u=k$.
		\item[\rm(ii)] $|\mathcal D_i|/w_i=P(i,u)P(n-k-i-1,k-u)$ and
		$|\mathcal A_i(t+1)|/w_i<q^{-(n-k-i)}Z_iZ_{n-k-i}$.
	\end{itemize}
\end{lemma}
\begin{proof}
	For $h\in\{i,i+1\}$, consider the $k$-spaces $F$ such that
	$F\cap E_{u+h}$ is a $u$-space contained in $E_{u+i}$.
	For $h=i$ these form $\mathcal A_i^*(t)$.
	For $h=i+1$ they form $\mathcal D_i$, since
	\[
	F\in\mathcal D_i
	\quad\Longleftrightarrow\quad
	u\leq\dim(F\cap E_{u+i})\leq\dim(F\cap E_{u+i+1})\leq u.
	\]
	
	Choose a $u$-space $U$ in $E_{u+i}$. By Lemma~\ref{lem:trace} applied
	in $V/U$, there are $q^{h(k-u)}\qb{n-u-h}{k-u}$ choices for a
	$(k-u)$-space $F/U$ disjoint from $E_{u+h}/U$.
	Since $F$ determines $U=F\cap E_{u+h}$, the number of such $F$ is
	\[
	\qb{u+i}u q^{h(k-u)}\qb{n-u-h}{k-u}
	=w_iP(i,u)P(n-k-h,k-u),
	\]
	where $w_i=q^{iu+(n-k)(k-u)}$.
	
	\textup{(i)}\quad Taking $h=i$ gives the formula for $|\mathcal A_i^*(t)|$.
	For $F\in\mathcal A_i(t)$, we have $\dim(F+E_{u+i})\leq k+i$.
	Since $k+i\leq n$, some $(k+i)$-space $W$ contains $F+E_{u+i}$.
	Conversely, every $k$-space in such a $W$ meets $E_{u+i}$ in dimension
	at least $k+(u+i)-(k+i)=u$. Counting the pairs $(W,F)$ with $E_{u+i}\leq W$ and $F\in\qb Wk$, we obtain
	\[
	|\mathcal A_i(t)|\leq\qb{n-u-i}{k-u}\qb{k+i}k
	=w_iP(i,k)P(n-k-i,k-u).
	\]
	If $i=0$ or $u=k$, then $\dim(F+E_{u+i})=k+i$ for every
	$F\in\mathcal A_i(t)$, so $W$ is unique. If $i>0$ and $u<k$,
	choose a $k$-space $F$ containing a $(u+1)$-space of $E_{u+i}$.
	Then $\dim(F+E_{u+i})<k+i<n$, so at least two choices of $W$
	are possible for this $F$.
	
	\textup{(ii)}\quad Taking $h=i+1$ gives the formula for $|\mathcal D_i|$.
	If $u=k$, then $\mathcal A_i(t+1)=\emptyset$. Otherwise, replacing
	$u$ by $u+1$ in the pair count in \textup{(i)} multiplies the leading power of $q$ by
	$x^{n-k-i}$, and so
	\[
	\frac{|\mathcal A_i(t+1)|}{w_i}
	\leq x^{n-k-i}P(i,k)P(n-k-i,k-u-1)
	<x^{n-k-i}Z_iZ_{n-k-i},
	\]
	where the strict inequality follows from $n-k-i\geq1$ and
	Lemma~\ref{lem:gaussian}\,\textup{(i)}.
\end{proof}

\subsection{Estimates for \texorpdfstring{$r=2$ and $n=2k$}{r=2 and n=2k}}\label{sec:pair-estimates}

\begin{proof}[Proof of Lemma~\ref{lem:pair-sums}]
	Let $r=2$, $n=2k$ and $k>t\geq2$. Then $j=k-t$,
	$w_0=w_j=q^{kj}$ and $w_i/w_0=x^{i(j-i)}$ for $0\leq i\leq j$.
	
	\textup{(i)}\quad Since $|\mathcal A_0(t)|=|\mathcal A_j(t)|=\qb{k+j}j=w_0P(k,j)$,
	for $0<i<j$ we have by Lemmas~\ref{lem:gaussian}\,\textup{(i)}
	and~\ref{lem:counts}\,\textup{(i)}
	\[
	\frac{|\mathcal A_i(t)|}{|\mathcal A_0(t)|}
	\leq x^{i(j-i)}P(i,k)\frac{P(k-i,j-i)}{P(k,j)}
	<x^{i(j-i)}Z_i\leq\left(\frac{x}{1-x}\right)^i\leq1.
	\]
	Here $P(i,k)<Z_i$, $P(k-i,j-i)\leq P(k,j)$ and $Z_i\leq(1-x)^{-i}$.
	
	\textup{(ii)}\quad Let $\Fc$ be a shifted $t$-intersecting family with
	$\Fc\nsubseteq\mathcal A_i(t)$ for all $0\leq i\leq j$.
	For each such $i$, apply Lemma~\ref{lem:loss} with $u=t+i$.
	Since $k-u=j-i$ and $n-u-j-1=k-i-1$, we obtain
	\[
	\begin{aligned}
		|\mathcal A_i(t)\setminus\Fc|
		&\geq q^{i(i+1)+(j+1)(j-i)}\qb{t+i-1}i\qb{k-i-1}{j-i}\\
		&=w_iP(i,t-1)P(j-i,t-1)\geq w_iP(i,1)P(j-i,1),
	\end{aligned}
	\]
	where the last inequality follows from $t\geq2$ and Lemma~\ref{lem:gaussian}\,\textup{(i)}.
	For $0<i<j$, we have $|\mathcal A_i(t)|\leq w_iZ_iZ_{j-i}$
	by Lemmas~\ref{lem:counts}\,\textup{(i)} and~\ref{lem:gaussian}\,\textup{(i)}.
	Subtracting the lower bound gives
	\[
	\frac{|\Fc\cap\mathcal A_i(t)|}{w_0}
	\leq x^{i(j-i)}\bigl(Z_iZ_{j-i}-P(i,1)P(j-i,1)\bigr).
	\]
	For each $p\in\{0,j\}$, we have $|\mathcal A_p(t)\setminus\Fc|/w_0\geq P(j,1)$.
	Since $|\mathcal A_0(t+1)|/w_0=x^kP(k,j-1)\leq x^kZ_{j-1}$,
	it suffices to show that
	\begin{equation}\label{eq:critical-sum}
		x^kZ_{j-1}+
		\sum_{i=1}^{j-1}x^{i(j-i)}
		\bigl(Z_iZ_{j-i}-P(i,1)P(j-i,1)\bigr)<P(j,1).
	\end{equation}
	
	Divide \eqref{eq:critical-sum} by $x$. For $a\geq1$ the ratio
	$P(a,1)/Z_a=\prod_{v=2}^{a+1}(1-x^v)$ is at most one and decreases with $x$.
	Thus, for $0<i<j$,
	\[
	Z_iZ_{j-i}-P(i,1)P(j-i,1)
	=Z_iZ_{j-i}\left(1-\frac{P(i,1)}{Z_i}\frac{P(j-i,1)}{Z_{j-i}}\right)
	\]
	is nonnegative and increasing in $x$. Since $i(j-i)\geq1$, the left-hand
	side after division increases with $x$, whereas
	$P(j,1)/x=(1-x^{j+1})/(x(1-x))$ decreases on $(0,1/2]$ since its numerator decreases and its denominator increases.
	It therefore suffices to prove \eqref{eq:critical-sum} at $x=1/2$.
	
	Let $x=1/2$. Then $P(a,1)=2-2^{-a}$. Since $k=j+t\geq j+2$, the
	left-hand side of \eqref{eq:critical-sum} is largest at $k=j+2$ for fixed $j$.
	For $j=1,2,3$ this gives $1/8$, $1$ and $23/16$, respectively,
	all less than $3/2\leq P(j,1)$.
	
	Let $j\geq4$. By Lemma~\ref{lem:gaussian}\,\textup{(ii)}, the difference
	in parentheses in \eqref{eq:critical-sum} is less than $7-(3/2)(7/4)<9/2$
	for $i=1,j-1$ and less than $(7/2)^2-(7/4)^2<10$ for $2\leq i\leq j-2$.
	In the latter range $i(j-i)\geq2(j-2)$. Thus the left-hand side of
	\eqref{eq:critical-sum} is less than
	\[
	7\cdot2^{-j-3}+9\cdot2^{1-j}+10(j-3)2^{-2(j-2)}
	\leq\frac{231}{128}<\frac{15}{8}\leq P(j,1).
	\]
	The sum is largest at $j=4$, since the first two terms halve at each step
	and the ratio of consecutive values of the third is $(j-2)/(4(j-3))\leq1/2$.
\end{proof}

\subsection{Estimates for the covers when \texorpdfstring{$r\geq3$}{r at least 3}}\label{sec:cover-estimates}

\begin{proof}[Proof of Lemma~\ref{lem:sums}]
	We now assume $r\geq3$ and $1\leq j<n-k$. Since $r-1\geq2$,
	the factor $q^{-(r-1)i(j-i)}$ in \eqref{eq:ratios} is at most $x^{2i(j-i)}$.
	To control the intermediate terms, we show that
	\begin{equation}\label{eq:interior-sum}
		T:=\sum_{i=1}^{j-1}Z_i x^{2i(j-i)}\leq2x^2.
	\end{equation}
	Indeed, $T=0$ for $j=1$ and $T=Z_1x^2\leq2x^2$ for $j=2$.
	For $j\geq3$, we have $i(j-i)\geq j-1$ for $0<i<j$, and so by
	Lemma~\ref{lem:gaussian}\,\textup{(ii)},
	\[
	T\leq\frac72(j-1)x^{2(j-1)}\leq7x^4\leq2x^2.
	\]
	Here $(j-1)x^{2(j-1)}$ decreases for $j\geq3$, as the ratio of consecutive
	terms is $jx^2/(j-1)\leq3/8$. Similarly, $Z_hx^h$ decreases for $h\geq1$,
	with ratio $x/(1-x^{h+1})<1$. Thus $Z_hx^h\leq Z_1x\leq1$ for $h\geq1$
	and $Z_hx^h\leq Z_2x^2\leq2/3$ for $h\geq2$.
	
	\textup{(i)}\quad Suppose first that $w_0>w_j$, so $p=0$.
	Since $rk-(r-1)n-\ell$ is a negative integer, by \eqref{eq:ratios}
	we have $w_j/w_0\leq x^j$ and hence $w_i/w_0\leq x^{i+2i(j-i)}$
	for $1\leq i\leq j$. For these indices, $n-k-i\geq1$ and so
	by Lemma~\ref{lem:counts}\,\textup{(ii)},
	$|\mathcal A_i(t+1)|/w_i<x^{n-k-i}Z_iZ_{n-k-i}\leq Z_i$.
	By Lemmas~\ref{lem:gaussian}\,\textup{(i)} and~\ref{lem:counts}, we also have
	\[
	\frac{|\mathcal A_i(t)|}{w_i}
	\leq P(i,k)P(n-k-i,k-t-(r-1)i)
	<Z_iP(n-k-1,k-t)=Z_i\frac{|\mathcal D_0|}{w_0},
	\]
	where the strict inequality uses $P(i,k)<Z_i$ for $i\geq1$.
	Separating the term $i=j$ from the sum, we obtain
	\[
	\max\left\{\frac{\sum_{i=1}^j|\mathcal A_i(t+1)|}{w_0},
	\frac{\sum_{i=1}^j|\mathcal A_i(t)|}{|\mathcal D_0|}\right\}
	<\sum_{i=1}^j Z_i\frac{w_i}{w_0}
	\leq Z_jx^j+xT\leq1.
	\]
	Here $T=0$ if $j=1$. For $j\geq2$, by \eqref{eq:interior-sum} we have
	$Z_jx^j+xT\leq2/3+2x^3\leq2/3+1/4$.
	
	Suppose now that $w_0<w_j$, so $p=j$. We prove the first inequality under the
	weaker assumption $w_0\leq w_j$ so that the estimate also applies in \textup{(ii)}.
	For $0\leq i<j$, we have $w_i/w_j\leq x^{2i(j-i)}$ by \eqref{eq:ratios}
	and $n-k-i\geq2$. Hence $Z_{n-k-i}x^{n-k-i}\leq2/3$.
	By Lemma~\ref{lem:counts}\,\textup{(ii)} and \eqref{eq:interior-sum},
	\[
	\frac{\sum_{i=0}^{j-1}|\mathcal A_i(t+1)|}{w_j}
	<\sum_{i=0}^{j-1} Z_i Z_{n-k-i}x^{n-k-i}\frac{w_i}{w_j}
	\leq\frac23(1+T)\leq1.
	\]
	The first inequality is strict by Lemma~\ref{lem:counts}\,\textup{(ii)},
	even when $q=j=2$ and the last inequality is an equality.
	
	For the second inequality, we use the following estimates, which also hold when $w_0=w_j$.
	Since $k-\ell=t+(r-1)j\geq3$ and $n-k-j-1\geq0$,
	it follows from Lemmas~\ref{lem:gaussian} and~\ref{lem:counts} that
	\[
	\frac{|\mathcal A_i(t)|}{w_i}<\frac72 Z_i\quad(0\leq i<j)
	\quad\text{and}\quad
	\frac{|\mathcal D_j|}{w_j}=P(j,k-\ell)P(n-k-j-1,\ell)\geq P(j,2).
	\]
	Since $0<x\leq1/2$, we have $x+x^{-1}\geq5/2$ and so
	\[
	\frac{P(1,2)}x=1+x+x^{-1}\geq\frac72
	\quad\text{and}\quad
	\frac{P(2,2)}{x^2}=(x+x^{-1})\frac{P(1,2)}x\geq\frac{35}4.
	\]
	
	Since $w_0<w_j$, we have $w_0/w_j\leq x^j$, and so by \eqref{eq:ratios}
	$w_i/w_j\leq x^{j-i+2i(j-i)}$ for $0<i<j$. Separating the term $i=0$, we obtain
	\[
	\frac{\sum_{i=0}^{j-1}|\mathcal A_i(t)|}{w_j}
	<\frac72(x^j+xT)\leq\frac72x\leq P(1,2)
	\leq\frac{|\mathcal D_j|}{w_j}.
	\]
	Here $x^j+xT=x$ for $j=1$, and $x^j+xT\leq x^2+2x^3\leq x$
	for $j\geq2$.
	
	\textup{(ii)}\quad Suppose that $w_0=w_j$. The first inequality follows from the estimate
	for $w_0\leq w_j$ in \textup{(i)}. If $j=1$, the second follows from the first,
	since both left-hand sides equal $|\mathcal A_0(t+1)|$
	and $w_j\leq|\mathcal D_j|$.
	
	Now let $j\geq2$. Since $n-k\geq3$, by Lemma~\ref{lem:counts}\,\textup{(ii)} we have
	\[
	\frac{|\mathcal A_0(t+1)|}{w_j}=\frac{|\mathcal A_0(t+1)|}{w_0}
	<x^{n-k}Z_{n-k}<\frac72x^3.
	\]
	Using \eqref{eq:interior-sum} for the remaining terms, we obtain
	\[
	\frac{|\mathcal A_0(t+1)|+\sum_{i=1}^{j-1}|\mathcal A_i(t)|}{w_j}
	<\frac72(x^3+T)\leq\frac{35}4 x^2
	\leq P(2,2)\leq\frac{|\mathcal D_j|}{w_j}.\qedhere
	\]
\end{proof}

\subsection{Comparison of the two endpoint families}\label{sec:end-estimates}

\begin{proof}[Proof of Lemma~\ref{lem:endpoints}]
	Let $r\geq3$, $j\geq1$ and $w_0=w_j$. By \eqref{eq:ratios}
	we have $\ell=rk-(r-1)n$, and so $\ell<t$ by $(r-1)n>rk-t$.
	
	\textup{(i)}\quad Suppose that $\ell=0$. Then $t+(r-1)j=k$ and so
	$\mathcal A_j(t)=\qb{E_{k+j}}k$.
	As $k-t=(r-1)j\geq j+1$ and $n-k\geq j+1$,
	it suffices to verify the middle inequality in
	\[
	\frac{|\mathcal A_j(t)|}{w_j}=P(j,k)<Z_j
	<P(j+1,j+1)\leq P(n-k,k-t)=\frac{|\mathcal A_0(t)|}{w_0}.
	\]
	The other two follow from Lemma~\ref{lem:gaussian}\,\textup{(i)}.
	As in the proof of Lemma~\ref{lem:gaussian}\,\textup{(ii)}, we have
	\[
	\frac{P(j+1,j+1)}{Z_j}
	=\frac{\prod_{h=j+2}^{2j+2}(1-x^h)}{1-x^{j+1}}
	\geq\frac{1-\sum_{h=j+2}^{2j+2}x^h}{1-x^{j+1}}>1,
	\]
	since $\sum_{h=j+2}^{2j+2}x^h<x^{j+2}/(1-x)\leq x^{j+1}$.
	
	\textup{(ii)}\quad Suppose that $\ell>0$. As $w_0=w_j$ and $t+(r-1)j=k-\ell$, it suffices by Lemma~\ref{lem:counts} to show
	\[
	P(h,k-t)<P(j,k-\ell)P(h-j,\ell)
	\]
	for $h=n-k$ and $h=n-k-1$.
	Indeed, these two choices yield, respectively,
	\[
	|\mathcal A_0(t)|<|\mathcal A_j^*(t)|\leq|\mathcal A_j(t)|
	\quad\text{and}\quad |\mathcal D_0|<|\mathcal D_j|.
	\]
	For both choices, $h\geq j$. Since $x^j+x^\ell\leq1$, we have
	$(1-x^{j+v})(1-x^{\ell+v})\geq1-x^v$ for every $v\geq1$.
	By the product formula, we obtain
	\[
	\frac{P(h,k-t)}{P(j,k-t)}
	\leq\prod_{v=1}^{h-j}\frac{1}{1-x^{j+v}}
	\leq\prod_{v=1}^{h-j}\frac{1-x^{\ell+v}}{1-x^v}
	=P(h-j,\ell).
	\]
	Since $\ell<t$ and $j\geq1$, Lemma~\ref{lem:gaussian}\,\textup{(i)} implies
	$P(j,k-t)<P(j,k-\ell)$. This proves the strict inequality even when $h=j$.
\end{proof}

\section*{Acknowledgments}
B. Lv is supported by the National Natural Science Foundation of China (12571347 \& 12131011), and the Beijing Natural Science Foundation (1252010). 
\bigskip

\noindent\textbf{Declaration on the use of AI.}\;
The authors used several versions of ChatGPT (mainly GPT-6 Astra) to assist
with performing technical calculations and exploring
simplifications of involved arguments.
All AI-assisted content was independently checked and reviewed by the
authors before being incorporated into the manuscript. The authors take
full responsibility for the manuscript.

{
	}
\end{document}